\pdfoutput=1
\documentclass[hidelinks,onefignum,onetabnum]{siamart251216}
\usepackage{amssymb,bm,booktabs,array,tabularx,graphicx,placeins,flafter}
\usepackage{algpseudocode,tikz}
\usetikzlibrary{arrows.meta,positioning,calc}
\usepackage[T1]{fontenc}
\usepackage[nopatch=eqnum]{microtype}
\hypersetup{pdftitle={A Functional Tensor Solver for Extremely Large-Scale Linear Systems},pdfauthor={Zhi-Long Han, Ting-Zhu Huang, Xi-Le Zhao, Chuan Wang, Michael K. Ng}}
\newsiamremark{remark}{Remark}

\headers{A Functional Tensor Solver}{Z.-L. Han, T.-Z. Huang, X.-L. Zhao, C. Wang, and M. K. Ng}
\title{A Functional Tensor Solver for Extremely Large-Scale Linear Systems}
\author{Zhi-Long Han\thanks{School of Mathematical Sciences, University of Electronic Science and Technology of China, Chengdu, Sichuan, P. R. China (\email{hzlmath@163.com}, \email{tingzhuhuang@126.com}, \email{xlzhao122003@163.com}).}
\and Ting-Zhu Huang\footnotemark[1]\kern0.4em\thanks{Corresponding authors: Ting-Zhu Huang and Xi-Le Zhao.}
\and Xi-Le Zhao\footnotemark[1]\kern0.4em\footnotemark[2]
\and Chuan Wang\thanks{Department of Mathematics, Hong Kong Baptist University, Kowloon Tong, Hong Kong (\email{chuanwang0518@163.com}, \email{michael-ng@hkbu.edu.hk}).}
\and Michael K. Ng\footnotemark[3]}

\usepackage{booktabs}
\usepackage{multirow}

\begin{document}
\maketitle

\begin{abstract}
Large-scale linear systems arising from high-dimensional problems, such as discretized partial differential equations and queueing models, are increasingly prevalent in scientific computing and engineering applications.
However, the size of the solution vector for such systems often grows exponentially with the dimension, making classical iterative methods impractical in terms of storage and computation. 
Recently, low-rank tensor methods have attracted attention, but classical discrete tensor methods still incur substantial computational costs for finely discretized high-dimensional problems.
To address this challenge, we propose a functional tensor solver (FT solver) for extremely large-scale linear systems, which delivers accurate and compact approximations of the solution even when classical methods become infeasible.
The driving force behind this solver is a kernel-based functional tensor-train (TT) representation, which factorizes the tensor function underlying the solution into univariate cores parameterized by fixed kernels and a small number of coefficients.
To efficiently determine these coefficients, we develop a sketched alternating least-squares algorithm with a tailored leverage-score sampling strategy, which updates each core by solving a small least-squares problem constructed from the sampled equations.
Theoretically, we establish a solution-error bound for the proposed FT solver and provide convergence guarantees for the developed algorithm under mild conditions.
Numerical experiments on Poisson, Helmholtz, and Riesz fractional diffusion equations and an overflow queueing model demonstrate the advantages of the proposed solver over existing methods in accuracy and computational efficiency, especially on systems with up to $10^{24}$ unknowns for which classical iterative methods become infeasible.
\end{abstract}



\section{Introduction}\label{sec:introduction}

Large-scale linear systems arising from high-dimensional problems are increasingly prevalent in scientific computing and engineering, with typical examples including discretized differential equations~\cite{bachmayr2016tensor}, stochastic models~\cite{kazeev2014direct}, uncertainty quantification~\cite{khoromskij2011tensor}, and computational imaging~\cite{SunTaiYuan2021,LiuSunTaiWangChang2024}. For such problems, the size of the solution vector grows exponentially with the dimension, making its explicit storage prohibitive. Although classical direct and iterative methods~\cite{davis2006direct,saad2003iterative} are highly effective in low-dimensional settings, they become impractical in both memory and computation in high dimensions. These difficulties motivate numerical methods that represent and compute the solution without explicitly forming the full vector~\cite{grasedyck2013literature}.

Low-rank tensor methods alleviate this difficulty by representing high-dimensional quantities in compressed formats~\cite{ZhuEtAl2025,WangZhengChanWen2026}. Representative formats include the CP and Tucker formats~\cite{KoldaBader2009}, the hierarchical Tucker format~\cite{Grasedyck2010}, and the tensor-train (TT) format~\cite{Oseledets2011}. In particular, the TT format represents a high-dimensional tensor as a chain of low-dimensional cores, and its storage grows only linearly in the dimension when the mode sizes and TT ranks remain bounded~\cite{Oseledets2011}. These formats have motivated a variety of tensor-based iterative solvers for high-dimensional linear systems~\cite{KressnerTobler2010,HoltzEtAl2012,Dolgov2013,DolgovSavostyanov2014,BucciPalittaRobol2025}. However, in classical discrete tensor methods, the size of each core still grows with the number of grid points in the corresponding dimension, leading to substantially increased storage and computational costs for finely discretized problems.

An alternative to discrete tensor representations is to regard the solution vector as samples of a continuous multivariate function on a tensor-product grid. Taking this viewpoint, Gu and Ng~\cite{GuNg2023} represent this function by a deep neural network and determine its parameters through sampled residual minimization. Although this approach decouples the number of parameters from the grid sizes, it does not explicitly exploit the low-rank structure, and the resulting nonlinear optimization can be computationally demanding. Low-rank representations of multivariate functions~\cite{BigoniEtAl2016,YangZhengBai2025} naturally exploit this structure to yield compact approximations. However, such representations are typically constructed from known function values, whereas the solution of a linear system is determined only by the system equations. This raises the question of whether one can retain the compactness of low-rank function representations while computing their parameters efficiently from the system equations.

To address this challenge, we propose the functional tensor solver (FT solver) for extremely large-scale linear systems, which delivers accurate and compact approximations of the solution even when classical methods become computationally infeasible.
The driving force behind this solver is a kernel-based functional TT representation, which naturally exploits the underlying low-rank and smooth structure of the solution, allowing it to be represented with only a small number of coefficients. 
To realize the computational potential of this representation, we develop a sketched alternating least-squares algorithm based on a divide-and-sketch philosophy. 
Exploiting the multilinear structure of the proposed representation, we reduce the original system to a sequence of highly overdetermined linear least-squares problems.
We then apply leverage-score sampling to each subproblem and solve the resulting small least-squares problem.
Since directly computing the leverage scores of these subproblems is prohibitive at this scale, we design a tailored sampling strategy that reduces high-dimensional sampling to small one-dimensional problems.
Extensive numerical experiments demonstrate the accuracy and efficiency of the FT solver on extremely large-scale linear systems.

The main contributions of this work are summarized as follows:
\begin{itemize}
	\item We propose the FT solver, which delivers accurate and compact approximations of high-dimensional solutions even when classical methods become infeasible. Its underlying kernel-based functional TT representation captures the low-rank and smooth structure of these solutions, allowing them to be represented with a small number of coefficients independent of the grid sizes.
	
	\item We develop a sketched alternating least-squares algorithm to determine these coefficients. Its tailored leverage-score sampling strategy selects informative equations without directly computing leverage scores and admits a sample complexity bound with no explicit dependence on the grid sizes. This allows the coefficients to be updated efficiently for extremely large-scale linear systems.
	
	\item We establish a solution-error bound showing that the error of the FT solver is controlled by the condition number of the system matrix and the errors of TT truncation and kernel interpolation. We also prove that the developed algorithm converges to a stationary point under mild conditions.
	
	\item Numerical experiments on Poisson, Helmholtz, Riesz fractional diffusion, and overflow queueing problems demonstrate the advantages of the FT solver over existing methods in accuracy and efficiency, especially on systems with up to $10^{24}$ unknowns where classical iterative methods become infeasible.
\end{itemize}

\subsection{Outline}
The paper is organized as follows. Subsection~\ref{subsec:related-work} reviews some related work. Section~\ref{sec:preliminaries} introduces common notation. Section~\ref{sec:problem} formulates the problem, and section~\ref{sec:lrtfs} presents the FT solver. Section~\ref{sec:theory} provides the theoretical analysis of the FT solver. 
Section~\ref{sec:experiments} reports the numerical experiments, section~\ref{sec:discussion} provides further discussion of the FT solver, and section~\ref{sec:conclusion} concludes the paper. 

\subsection{Related work}\label{subsec:related-work}
In this subsection, we review three lines of related work and discuss their connections to the proposed FT solver.

\paragraph{Tensor-decomposition-based solvers}
Tensor-decomposition-based solvers keep the iterates in low-rank tensor formats~\cite{grasedyck2013literature, Bachmayr2023} and mainly follow two strategies~\cite{bachmayr2016tensor}.
One strategy applies a classical iterative method to low-rank tensors and truncates the ranks after each step, such as tensor-product Krylov methods~\cite{KressnerTobler2010}, projection methods in tensor format~\cite{BallaniGrasedyck2013}, and the TT generalized minimal residual method (TT-GMRES)~\cite{Dolgov2013}. The other strategy directly optimizes the low-rank parameters by minimizing a residual or energy functional, such as Riemannian optimization on fixed-rank manifolds~\cite{KressnerEtAl2016}. 
For the TT format, this optimization often updates one or two cores at a time through small linear subproblems, as in the alternating linear scheme~\cite{HoltzEtAl2012}, density matrix renormalization group methods~\cite{OseledetsDolgov2012}, and alternating minimal energy (AMEn) methods~\cite{DolgovSavostyanov2014}.
However, these solvers still incur costs that depend on the grid resolution, making them expensive for finely discretized high-dimensional problems.

\paragraph{Deep-learning-based solvers}
Deep learning has been used to accelerate classical iterative solvers~\cite{GreenfeldEtAl2019,KanedaEtAl2023}, but these approaches generally retain full-vector iterations, limiting their applicability to extremely large-scale systems.
Gu and Ng~\cite{GuNg2023} instead represent the solution vector as the values of a deep neural network at the grid points and train the network from the residuals at sampled rows, so that the number of parameters is independent of the grid sizes. Yet all network parameters must be determined jointly by nonlinear optimization, which is computationally demanding.

\paragraph{Randomized least-squares methods}
Randomized least-squares methods are classical tools for solving large-scale least-squares problems~\cite{DrineasEtAl2011,Woodruff2014}. A common approach is to sample rows of the system according to a given probability distribution and then solve the reduced system. With a suitable distribution, such as one based on leverage scores, the solution of the reduced system is quasi-optimal and the required number of samples is independent of the number of equations. 
This property makes such randomized methods well suited to highly overdetermined problems, including those arising in randomized tensor computations~\cite{CheWei2019,CheWeiYan2025} and their alternating least-squares subproblems~\cite{BharadwajEtAl2024,LarsenKolda2022}. However, because the number of sampled equations must be at least the number of unknowns to preserve full column rank, directly sampling a square system does not yield a smaller full-rank least-squares problem.

In contrast to these methods, the FT solver shifts the solution representation from discrete grid values to a continuous low-rank tensor function. This shift decouples the number of coefficients from the grid sizes, so that each core update becomes a highly overdetermined linear least-squares problem. Consequently, it admits an efficient solution by row sampling, whereas the original square system does not.

\section{Notation and preliminaries}\label{sec:preliminaries}
This section introduces the notation and reviews basic definitions for tensors and reproducing kernel Hilbert spaces (RKHSs).

\subsection{Notation}\label{subsec:notation}

Scalars, vectors, matrices, and tensors are denoted by italic letters (e.g., $u$), bold lowercase letters (e.g., $\mathbf u$), bold uppercase letters (e.g., $\mathbf U$), and calligraphic letters (e.g., $\mathcal U$), respectively. The notation $\|\cdot\|_2$ denotes the Euclidean norm for vectors and the spectral norm for matrices, while $\|\cdot\|_F$ denotes the Frobenius norm. For a matrix $\mathbf A$, we write $\kappa_2(\mathbf A)$ for its spectral condition number. The symbol $\otimes$ denotes the Kronecker product.

We next introduce the tensor-product grid and its associated notation. For $j=1,\ldots,d$, let $I_j\subset\mathbb R$ be a compact interval and let $\Gamma_j=\{x_{j,1},\ldots,x_{j,N_j}\}\subset I_j$ be a one-dimensional grid of size $N_j$. The corresponding tensor-product grid is defined as
\begin{equation}\label{eq:global-grid}
	\Gamma=\Gamma_1\times\cdots\times\Gamma_d.
\end{equation}
Its multi-index set is $\Lambda=\prod_{j=1}^d\{1,\ldots,N_j\}$, and the total number of grid points is $n=\prod_{j=1}^d N_j$. For each multi-index $\boldsymbol\alpha=(\alpha_1,\ldots,\alpha_d)\in\Lambda$, the corresponding grid point is $\mathbf x_{\boldsymbol\alpha}=(x_{1,\alpha_1},\ldots,x_{d,\alpha_d})$. For a grid vector $\mathbf v\in\mathbb R^n$, we define its root-mean-square norm by $\|\mathbf v\|_\Gamma=n^{-1/2}\|\mathbf v\|_2$.

\subsection{Tensor vectorization and TT representation}\label{subsec:tt-preliminaries}

We first recall tensor vectorization, which relates $d$th-order tensors on $\Gamma$ to vectors in $\mathbb R^n$.

\begin{definition}[Tensor vectorization~\cite{KoldaBader2009}]\label{def:vec}
	For a tensor $\mathcal U\in\mathbb R^{N_1\times\cdots\times N_d}$, its vectorization $\mathbf u=\operatorname{vec}(\mathcal U)\in\mathbb R^n$ is defined by $u_{\iota(\boldsymbol\alpha)}=\mathcal U(\alpha_1,\ldots,\alpha_d)$ for $\boldsymbol\alpha\in\Lambda$, where
	\begin{equation}\label{eq:vec}
		\iota(\boldsymbol\alpha)=\alpha_1+\sum_{j=2}^d(\alpha_j-1)\prod_{k=1}^{j-1}N_k.
	\end{equation}
	For notational convenience, we write $u_{\boldsymbol\alpha}=u_{\iota(\boldsymbol\alpha)}$ and use the same multi-index convention for matrix rows and columns associated with the grid $\Gamma$.
\end{definition}

We next recall the TT and TT-matrix representations, which represent high-dimensional tensors and matrices through sequences of low-dimensional cores.

\begin{definition}[Tensor-train representation~\cite{Oseledets2011}]\label{def:tt}
	A tensor $\mathcal U\in\mathbb R^{N_1\times\cdots\times N_d}$ is said to admit a TT representation with TT ranks $(r_0,\ldots,r_d)$, where $r_0=r_d=1$, if
	\begin{equation}\label{eq:discrete-tt}
		\mathcal U(\alpha_1,\ldots,\alpha_d)
		=
		\mathbf U^{(1)}(\alpha_1)\mathbf U^{(2)}(\alpha_2)\cdots\mathbf U^{(d)}(\alpha_d),
		\qquad
		\mathbf U^{(j)}(\alpha_j)\in\mathbb R^{r_{j-1}\times r_j}.
	\end{equation}
	Equivalently, the $j$th TT core is a third-order tensor in $\mathbb R^{r_{j-1}\times N_j\times r_j}$.
\end{definition}

\begin{definition}[TT-matrix representation~\cite{Oseledets2011}]\label{def:tt-matrix}
	A matrix $\mathbf A\in\mathbb R^{n\times n}$ with $n=\prod_{k=1}^d N_k$ is said to admit a TT-matrix representation with TT-matrix ranks $(R_0,\ldots,R_d)$, where $R_0=R_d=1$, if
	\begin{equation}\label{eq:lr-tt-matrix}
		\mathbf A(\alpha_1,\ldots,\alpha_d;\beta_1,\ldots,\beta_d)
		=\mathbf A^{(1)}(\alpha_1,\beta_1)\cdots
		\mathbf A^{(d)}(\alpha_d,\beta_d),
	\end{equation}
	where $\mathbf A^{(k)}(\alpha_k,\beta_k)\in\mathbb R^{R_{k-1}\times R_k}$ for $\alpha_k,\beta_k=1,\ldots,N_k$ and $k=1,\ldots,d$. Equivalently, the $k$th TT-matrix core is a fourth-order tensor in $\mathbb R^{R_{k-1}\times N_k\times N_k\times R_k}$.
\end{definition}

\subsection{Reproducing kernel Hilbert spaces}\label{subsec:rkhs-preliminaries}
We next recall the basic properties of RKHSs \cite{Aronszajn1950}, which provide a flexible framework for function approximation. 
Let $\mathcal X$ be a nonempty set.
A symmetric function $K\colon\mathcal X\times\mathcal X\to\mathbb R$ is positive definite if, for any finite set $Z=\{z_i\}_{i=1}^q\subset\mathcal X$, the Gram matrix $\mathbf K_Z=[K(z_i,z_j)]_{i,j=1}^q$ satisfies $\mathbf a^\top\mathbf K_Z\mathbf a\ge 0$ for all $\mathbf a\in\mathbb R^q$. 
Every positive-definite kernel induces a unique RKHS $\mathcal H_K$ of real-valued functions on $\mathcal X$ \cite{Aronszajn1950}. Its defining reproducing property is given by
\begin{equation}\label{eq:reproducing-property}
	f(z)=\langle f,K(\cdot,z)\rangle_{\mathcal H_K},\qquad f\in\mathcal H_K,\quad z\in\mathcal X,
\end{equation}
where $K(\cdot,z)\in\mathcal H_K$ and $\langle\cdot,\cdot\rangle_{\mathcal H_K}$ denotes the RKHS inner product.

An important property of RKHSs is the existence of finite kernel representations. The representer theorem~\cite{ScholkopfHerbrichSmola2001} shows that any minimizer of the sum of a loss depending on finitely many function evaluations and a strictly increasing function of the RKHS norm admits a finite kernel expansion at the evaluation points. Moreover, for any finite set of centers $Z=\{z_i\}_{i=1}^q\subset\mathcal X$, any function of the form
\begin{equation}\label{eq:representer-expansion}
	f(\cdot)=\sum_{i=1}^q a_i K(\cdot,z_i)
\end{equation}
belongs to $\mathcal H_K$ with $\|f\|_{\mathcal H_K}^2=\mathbf a^\top\mathbf K_Z\mathbf a$, where $\mathbf a=(a_1,\ldots,a_q)^\top\in\mathbb R^q$.

\section{Problem formulation}\label{sec:problem}

This section formulates the extremely large-scale linear systems considered in this paper and discusses their computational challenges.

We consider the consistent linear system
\begin{equation}\label{eq:matrix-system}
	\mathbf A\mathbf u=\mathbf b,\qquad
	\mathbf A\in\mathbb R^{n\times n},\qquad
	\mathbf u,\mathbf b\in\mathbb R^n,
\end{equation}
arising from high-dimensional problems on the tensor-product grid $\Gamma$ defined in \eqref{eq:global-grid}, where $n=\prod_{j=1}^d N_j$ is the number of unknowns.
Since each unknown represents a solution value at a grid point, the solution vector naturally has a $d$th-order tensor structure. 
Let $\mathbf u^\star$ be an exact solution of \eqref{eq:matrix-system}. By Definition~\ref{def:vec}, we write $\mathbf u^\star=\operatorname{vec}(\mathcal U^\star)$, where $\mathcal U^\star\in\mathbb R^{N_1\times\cdots\times N_d}$ is the corresponding solution tensor.

For many linear systems, the nonzero entries of the $\boldsymbol\alpha$th row $\mathbf a_{\boldsymbol\alpha}^\top$ of $\mathbf A$ and the entry $b_{\boldsymbol\alpha}$ of $\mathbf b$ can be evaluated on demand from $\boldsymbol\alpha\in\Lambda$ without assembling $\mathbf A$ or storing $\mathbf b$. Following~\cite{GuNg2023}, we focus on such systems. For example, in a finite-difference discretization, the nonzero entries of $\mathbf a_{\boldsymbol\alpha}^\top$ are determined by the local stencil around $\mathbf x_{\boldsymbol\alpha}$, and $b_{\boldsymbol\alpha}$ is the source term evaluated at $\mathbf x_{\boldsymbol\alpha}$. In this setting, if an approximate solution $\mathbf u\in\mathbb R^n$ supports entrywise evaluation, the residual of the $\boldsymbol\alpha$th equation
\begin{equation}\label{eq:residual-entry}
	(\mathbf A\mathbf u-\mathbf b)_{\boldsymbol\alpha}
	=\mathbf a_{\boldsymbol\alpha}^\top\mathbf u-b_{\boldsymbol\alpha}
\end{equation}
requires only the nonzero entries of $\mathbf a_{\boldsymbol\alpha}^\top$ and the corresponding entries of $\mathbf u$, allowing the residuals of selected equations to be evaluated without processing all equations.

Even when the entries of $\mathbf A$ and $\mathbf b$ can be evaluated on demand, classical iterative methods still face significant challenges in storing and updating the solution vector. If each dimension has $N$ grid points, the number of unknowns $n=N^d$ grows exponentially with $d$. For large $d$ or fine grids, even storing a single solution vector may become impractical. These observations motivate a compact representation that avoids storing the full vector and enables efficient solution of \eqref{eq:matrix-system}.

\section{The FT solver}\label{sec:lrtfs}
This section presents the FT solver for the extremely large-scale linear system \eqref{eq:matrix-system}.
The solver uses a kernel-based functional TT representation to parameterize the solution compactly and a sketched alternating least-squares algorithm with tailored leverage-score sampling to determine its coefficients efficiently.
We detail these components and the overall algorithm in subsections~\ref{subsec:lrtfs-representation}--\ref{subsubsec:lrtfs-overall}.

\subsection{Kernel-based functional TT representation}\label{subsec:lrtfs-representation}

As discussed in section~\ref{sec:problem}, storing the full solution vector is impractical for large $d$, and even the TT representation in Definition~\ref{def:tt} has core sizes that grow linearly with the grid sizes $N_j$ and thus remains costly on fine grids.
To address this challenge, we propose a kernel-based functional TT representation, which naturally exploits the underlying low-rank and smooth structure of the solution and allows large-scale solutions to be represented with a small number of coefficients. 

Specifically, instead of treating the solution as a discrete vector, we represent it as samples of a low-rank tensor function $u\colon I_1\times\cdots\times I_d\to\mathbb R$ on the grid $\Gamma$. To obtain a compact representation, we factorize $u$ into a product of matrix-valued univariate functions and parameterize their entries using finite kernel expansions. This leads to the following definition.

\begin{definition}[Kernel-based functional TT representation]\label{def:kftt}
	For each $j=1,\ldots,d$, let $K_j\colon I_j\times I_j\to\mathbb R$ be a positive-definite kernel and $z_{j1},\ldots,z_{jM_j}\in I_j$ be distinct kernel centers.
	A function $u\colon I_1\times\cdots\times I_d\to\mathbb R$ is said to admit a kernel-based functional TT representation with TT ranks $\mathbf r=(r_0,\ldots,r_d)$, where $r_0=r_d=1$, if
	\begin{equation}\label{eq:lr-function}
		u(\mathbf x)
		=\mathbf G^{(1)}(x_1)\cdots\mathbf G^{(d)}(x_d),
		\qquad \mathbf x\in I_1\times\cdots\times I_d,
	\end{equation}
	where each matrix-valued core $\mathbf G^{(j)}\colon I_j\to\mathbb R^{r_{j-1}\times r_j}$ takes the form
	\begin{equation}\label{eq:lr-cores}
		\mathbf G^{(j)}(x_j)
		=\sum_{i=1}^{M_j}\mathbf C_i^{(j)}\psi_i^{(j)}(x_j),
		\qquad
		\mathbf C_i^{(j)}\in\mathbb R^{r_{j-1}\times r_j},
	\end{equation}
	with the kernel dictionary functions $\psi_i^{(j)}(x_j)=K_j(x_j,z_{ji})$ for $i=1,\ldots,M_j$.
\end{definition}

To approximate the solution vector $\mathbf u^\star$ of \eqref{eq:matrix-system}, we evaluate $u$ on the grid $\Gamma$ to obtain a grid vector $\mathbf u{}=u|_\Gamma\in\mathbb R^n$ with entries $u_{\boldsymbol\alpha}=u(\mathbf x_{\boldsymbol\alpha})$. With $\mathbf M=(M_1,\ldots,M_d)$, the collection of all such vectors forms the model class
\begin{equation}\label{eq:lr-model-class}
	\mathcal M_{\mathbf r,\mathbf M}
	=\bigl\{u|_\Gamma:\ u\text{ admits the representation in Definition~\ref{def:kftt}}\bigr\}.
\end{equation}

For a vector in $\mathcal M_{\mathbf r,\mathbf M}$, the proposed representation parameterizes the $j$th core using only $M_j$ coefficient matrices with a fixed kernel dictionary, rather than the $N_j$ matrices in the discrete TT representation of Definition~\ref{def:tt}. With $r_j\le r$, $M_j\le M$, and $N_j=N$, the proposed representation requires $O(dMr^2)$ coefficients, compared with $O(dNr^2)$ entries for the discrete TT representation and $N^d$ entries for the full solution vector. In particular, for fixed dictionary sizes and TT ranks, the number of coefficients to be stored and determined is independent of the grid sizes.

Beyond its storage advantages, the kernel-based functional TT representation offers a key computational advantage: any grid vector $\mathbf u\in\mathcal M_{\mathbf r,\mathbf M}$ depends linearly on the coefficients of each core when the other cores are fixed. For $j=1,\ldots,d$, let $\mathbf c_j=\operatorname{vec}(\mathcal C^{(j)})\in\mathbb R^{p_j}$ with $p_j=r_{j-1}M_jr_j$, where $\mathcal C^{(j)}\in\mathbb R^{r_{j-1}\times M_j\times r_j}$ has slices $\mathcal C^{(j)}(:,i,:)=\mathbf C_i^{(j)}$. This linearity is formalized in the following proposition.

\begin{proposition}\label{prop:frame}
	Let $u$ admit the kernel-based functional TT representation in Definition~\ref{def:kftt}, and let $\mathbf u=u|_\Gamma\in\mathcal M_{\mathbf r,\mathbf M}$. For each $j=1,\ldots,d$, we have
	\begin{equation}\label{eq:lr-frame}
		\mathbf u=\boldsymbol\Phi_j\mathbf c_j,
		\qquad
		\boldsymbol\Phi_j(\boldsymbol\alpha,:)
		=\mathbf R_j(\boldsymbol\alpha_{>j})^\top
		\otimes\boldsymbol\psi_j(x_{j,\alpha_j})^\top
		\otimes\mathbf L_j(\boldsymbol\alpha_{<j}),
	\end{equation}
	where the frame matrix $\boldsymbol\Phi_j\in\mathbb R^{n\times p_j}$ is independent of $\mathbf c_j$, the kernel dictionary vector is $\boldsymbol\psi_j(x_j)=(\psi_1^{(j)}(x_j),\allowbreak\ldots,\allowbreak\psi_{M_j}^{(j)}(x_j))^\top\in\mathbb R^{M_j}$, and the left and right environments $\mathbf L_j$ and $\mathbf R_j$ are given by
	\begin{align}
		\mathbf L_j(\boldsymbol\alpha_{<j})
		&=\mathbf G^{(1)}(x_{1,\alpha_1})\cdots\mathbf G^{(j-1)}(x_{j-1,\alpha_{j-1}}),\label{eq:lr-left}\\
		\mathbf R_j(\boldsymbol\alpha_{>j})
		&=\mathbf G^{(j+1)}(x_{j+1,\alpha_{j+1}})\cdots\mathbf G^{(d)}(x_{d,\alpha_d}),\label{eq:lr-right}
	\end{align}
	with $\boldsymbol\alpha_{<j}=(\alpha_1,\ldots,\alpha_{j-1})$, $\boldsymbol\alpha_{>j}=(\alpha_{j+1},\ldots,\alpha_d)$, and $\mathbf L_1=\mathbf R_d=1$.
\end{proposition}

Proposition~\ref{prop:frame} follows by substituting \eqref{eq:lr-cores} into \eqref{eq:lr-function} and vectorizing $\mathcal C^{(j)}$ as in Definition~\ref{def:vec}. This linearity property provides the basis for efficiently determining the coefficients in subsection~\ref{subsec:lrtfs-core}. 

\subsection{Sketched alternating least squares}\label{subsec:lrtfs-core}
Rather than determining all entries of $\mathbf u^\star$ directly, the FT solver only needs to determine a small number of core coefficients. To compute them efficiently, we first derive sketched alternating updates and then develop a tailored leverage-score sampling strategy to select informative equations.

\subsubsection{Sketched alternating updates}\label{subsubsec:lrtfs-updates}
We first formulate the solution of \eqref{eq:matrix-system} as a least-squares problem for the core coefficients. Since the proposed representation is invariant under rescaling between adjacent cores and the core subproblems can be ill-conditioned, we add a ridge penalty to control the magnitude of the coefficients and stabilize the alternating updates. This leads to the regularized least-squares problem
\begin{equation}\label{eq:lr-objective}
	\min_{\mathbf c_1,\ldots,\mathbf c_d}\ \frac1{2n}\|\mathbf A\mathbf u_{\boldsymbol\theta}-\mathbf b\|_2^2+\frac\lambda2\sum_{j=1}^d\|\mathbf c_j\|_2^2,
\end{equation}
where $\mathbf u_{\boldsymbol\theta}\in\mathcal M_{\mathbf r,\mathbf M}$ is parameterized by $\boldsymbol\theta=(\mathbf c_1,\ldots,\mathbf c_d)$ and $\lambda\ge0$ is a ridge weight.

To efficiently solve \eqref{eq:lr-objective}, we adopt a divide-and-sketch strategy: we first exploit the linearity in each core to decompose \eqref{eq:lr-objective} into a sequence of linear least-squares subproblems and then accelerate their solution through sketching.

First, we alternately update the core coefficient vectors $\mathbf c_j$ for $j=1,\ldots,d$. By Proposition~\ref{prop:frame}, fixing all other cores gives $\mathbf u_{\boldsymbol\theta}=\boldsymbol\Phi_j\mathbf c_j$, so the subproblem for $\mathbf c_j$ is
\begin{equation}\label{eq:lr-core-problem}
	\min_{\mathbf c_j\in\mathbb R^{p_j}}\ \frac1{2n}\|\mathbf A\boldsymbol\Phi_j\mathbf c_j-\mathbf b\|_2^2+\frac\lambda2\|\mathbf c_j\|_2^2.
\end{equation}

Next, we accelerate the solution of each subproblem through row sketching. Unlike the original square system \eqref{eq:matrix-system}, the subproblem \eqref{eq:lr-core-problem} is highly overdetermined ($p_j\ll n$). We therefore introduce a sampling matrix $\mathbf S\in\mathbb R^{m\times n}$ with $m\ll n$ and solve the sketched subproblem
\begin{equation}\label{eq:lr-sampled-problem}
	\min_{\mathbf c_j\in\mathbb R^{p_j}}\ \frac{1}{2n}\|\mathbf S(\mathbf A\boldsymbol\Phi_j\mathbf c_j-\mathbf b)\|_2^2+\frac{\lambda}{2}\|\mathbf c_j\|_2^2.
\end{equation}
As in \eqref{eq:residual-entry}, the rows of $\mathbf S\mathbf A\boldsymbol\Phi_j$ can be evaluated without forming $\mathbf A$ or $\boldsymbol\Phi_j$. Thus, each core update solves a small $m\times p_j$ regularized linear least-squares problem instead of an $n\times p_j$ one. 
To select informative equations efficiently, we next develop a tailored leverage-score sampling strategy.

\subsubsection{Tailored leverage-score sampling}\label{subsubsec:lrtfs-sampling}

Leverage-score sampling is a classical and effective way to construct the sampling matrix $\mathbf S$~\cite{Woodruff2014}. 
However, directly computing the leverage scores of $\mathbf B_j=\mathbf A\boldsymbol\Phi_j\in\mathbb R^{n\times p_j}$ is prohibitive for large $n$.
To overcome this difficulty, we develop a tailored leverage-score sampling strategy, which exploits the low-rank structures of the system matrix and the proposed representation to reduce high-dimensional sampling to one-dimensional problems and the smooth structure to further reduce the sizes of these problems.
We first  recall the definitions of a sampling matrix and leverage scores.

\begin{definition}[Sampling matrix~\cite{DrineasEtAl2011,LarsenKolda2022}]\label{def:sampling}
	Let $\zeta=(\zeta_1,\ldots,\zeta_n)$ be a probability distribution on $\{1,\ldots,n\}$. Given $m$ independent samples $i_1,\ldots,i_m$ drawn from $\zeta$, the sampling matrix $\mathbf S\in\mathbb R^{m\times n}$ is defined by $\mathbf S(a,:)=\mathbf e_{i_a}^\top/\sqrt{m\zeta_{i_a}}$ for $a=1,\ldots,m$, where $\mathbf e_i\in\mathbb R^n$ is the $i$th unit vector.
\end{definition}

\begin{definition}[Leverage scores~\cite{DrineasEtAl2011,Woodruff2014}]\label{def:leverage}
	For a matrix $\mathbf F$ of rank $t\ge1$, let $\mathbf Q_{\mathbf F}$ have orthonormal columns spanning $\operatorname{range}(\mathbf F)$. The $i$th leverage score of $\mathbf F$ is $\|\mathbf Q_{\mathbf F}(i,:)\|_2^2$, and the $i$th normalized leverage score is $\|\mathbf Q_{\mathbf F}(i,:)\|_2^2/t$.
\end{definition}

We now detail the tailored leverage-score sampling strategy.
First, we exploit the low-rank structure to reduce high-dimensional sampling to one-dimensional problems.
To this end, we construct a structured matrix whose leverage scores provide upper bounds for those of $\mathbf B_j$ and have a product form.
Specifically, suppose that $\mathbf A$ admits the TT-matrix representation \eqref{eq:lr-tt-matrix}.
The TT core slices of $\mathbf A\mathbf u_{\boldsymbol\theta}=\mathbf B_j\mathbf c_j$ are given by
\begin{equation}\label{eq:lr-au-cores}
	\widetilde{\mathbf G}^{(k)}(\alpha_k)
	=\sum_{\beta_k=1}^{N_k}
	\mathbf A^{(k)}(\alpha_k,\beta_k)
	\otimes\mathbf G^{(k)}(x_{k,\beta_k}),
	\qquad k=1,\ldots,d.
\end{equation}
For each $j=1,\ldots,d$, let $\widetilde{\mathbf L}_j$ and $\widetilde{\mathbf R}_j$ be the corresponding left and right environments defined as in \eqref{eq:lr-left}--\eqref{eq:lr-right}, and let $\widetilde{\boldsymbol\psi}_j(\alpha_j)=\operatorname{vec}\bigl(\sum_{\beta_j=1}^{N_j}\mathbf A^{(j)}(\alpha_j,\beta_j)\otimes\boldsymbol\psi_j(x_{j,\beta_j})\bigr)$. We then define the enlarged frame matrix $\widetilde{\boldsymbol\Phi}_j\in\mathbb R^{n\times(R_{j-1}R_j)^2p_j}$ by
\begin{equation}\label{eq:lr-enlarged-frame}
	\widetilde{\boldsymbol\Phi}_j(\boldsymbol\alpha,:)
	=\widetilde{\mathbf R}_j(\boldsymbol\alpha_{>j})^\top
	\otimes\widetilde{\boldsymbol\psi}_j(\alpha_j)^\top
	\otimes\widetilde{\mathbf L}_j(\boldsymbol\alpha_{<j}).
\end{equation}
The following proposition shows that $\widetilde{\boldsymbol\Phi}_j$ yields a factorized sampling distribution.
\begin{proposition}\label{prop:enlarged-frame}
	Suppose that $\mathbf A$ admits the TT-matrix representation \eqref{eq:lr-tt-matrix}, and let $\widetilde{\boldsymbol\Phi}_j$ be defined by \eqref{eq:lr-enlarged-frame}. Then $\operatorname{range}(\mathbf B_j)\subseteq\operatorname{range}(\widetilde{\boldsymbol\Phi}_j)$. Moreover, if $\widetilde{\boldsymbol\Phi}_j$ has positive rank, its normalized leverage scores satisfy
	\begin{equation}\label{eq:lr-leverage-product}
		\zeta_{\boldsymbol\alpha}^{(j)}
		=\zeta_j^{\mathrm L}(\boldsymbol\alpha_{<j})
		\zeta_j^\psi(\alpha_j)
		\zeta_j^{\mathrm R}(\boldsymbol\alpha_{>j}),
	\end{equation}
	where $\zeta_j^{\mathrm L}$, $\zeta_j^\psi$, and $\zeta_j^{\mathrm R}$ are the normalized leverage scores of the matrices with rows $\widetilde{\mathbf L}_j(\boldsymbol\alpha_{<j})$, $\widetilde{\boldsymbol\psi}_j(\alpha_j)^\top$, and $\widetilde{\mathbf R}_j(\boldsymbol\alpha_{>j})^\top$, respectively.
\end{proposition}

The proof of Proposition~\ref{prop:enlarged-frame} is given in Appendix~\ref{app:cwr-proofs}. Since $\operatorname{range}(\mathbf B_j)\subseteq\operatorname{range}(\widetilde{\boldsymbol\Phi}_j)$, we can sample from the factorized distribution \eqref{eq:lr-leverage-product} instead of computing the leverage scores of $\mathbf B_j$. Moreover, the TT structure of the left and right factors enables coordinate-wise sampling from this distribution without forming $\widetilde{\boldsymbol\Phi}_j$~\cite{BharadwajEtAl2024}.

Next, we exploit the smooth structure of the proposed representation to further reduce the cost of one-dimensional sampling. 
Specifically, instead of computing probabilities for all $N_k$ grid points in dimension $k$, we partition the index set of $\Gamma_k$ into $\min(M_k,N_k)$ contiguous cells $Q_k$. 
At each coordinate-wise sampling step, we construct a conditional distribution over these cells as in \eqref{eq:lr-leverage-product} using the factor values at their middle grid points, each scaled by the square root of the cell size. 
The sampling probability $\widehat\zeta_{\mathcal Q}^{(j)}$ of a product cell $\mathcal Q=Q_1\times\cdots\times Q_d$ is given by the product of the corresponding conditional probabilities. 
We then sample a grid point uniformly within the selected product cell, yielding the sampling probability
\begin{equation}\label{eq:lr-cell-prob}
	\widehat\zeta_{\boldsymbol\alpha}^{(j)}
	=\frac{\widehat\zeta_{\mathcal Q}^{(j)}}{\prod_{k=1}^d|Q_k|},
	\qquad \boldsymbol\alpha\in\mathcal Q,
\end{equation}
where $|Q_k|$ denotes the number of indices in $Q_k$. Thus, each one-dimensional sampling problem involves at most $M_k$ representative grid points rather than all $N_k$ grid points.

Finally, we construct the sampling matrix $\mathbf S_j$ for the $j$th core update from the approximate sampling distribution $\widehat\zeta^{(j)}$ according to Definition~\ref{def:sampling}.

Unlike in existing leverage-score sampling methods~\cite{Woodruff2014,LarsenKolda2022,BharadwajEtAl2024}, even computing the leverage scores of $\mathbf B_j$ is prohibitive in our setting because the system matrix $\mathbf A$ is extremely large and couples different dimensions. Our strategy enables leverage-score sampling without processing all rows of $\mathbf B_j$. This makes the algorithm efficient for extremely large-scale systems and effective for problems with localized solutions.
\begin{algorithm}[t]
	\caption{FT solver}\label{alg:lrtfs}
	\begin{algorithmic}[1]
		\Require Kernel dictionaries and TT ranks; batch size $m$; ridge weight $\lambda$; tolerances $\tau_{\mathrm f},\tau_\delta$; maximum and minimum sweeps $T_{\max},T_{\min}$; initial coefficients $\boldsymbol\theta^{[0]}$.
		\State Set $\boldsymbol\theta\gets\boldsymbol\theta^{[0]}$ and uniformly select a monitoring set $\Lambda_0\subset\Lambda$.
		
		\Statex \textit{Stage 1: Resampling}
		\For{$t=1,\ldots,T_{\max}$}
		\For{$j=1,\ldots,d$}
		\State Construct $\mathbf S_j$ from $\widehat\zeta^{(j)}$ using the current cores as in subsection~\ref{subsubsec:lrtfs-sampling}.
		\State Update $\mathbf c_j$ by solving \eqref{eq:lr-sampled-problem} with $\mathbf S=\mathbf S_j$.
		\EndFor
		\State Compute $\delta_t$ by \eqref{eq:lr-change}.
		\State \textbf{if} $\delta_t<\tau_{\mathrm f}$ \textbf{then break}
		\EndFor
		
		\Statex \textit{Stage 2: Fixed sampling}
		\State Let $t_1$ be the last sweep of Stage 1 and construct $\mathbf S$ from $\zeta=\frac{1}{d}\sum_{j=1}^d\widehat\zeta^{(j)}$.
		\For{$t=t_1+1,\ldots,t_1+T_{\max}$}
		\State Successively update $\mathbf c_1,\ldots,\mathbf c_d$ by solving \eqref{eq:lr-sampled-problem} with the fixed $\mathbf S$.
		\State Compute $\delta_t$ by \eqref{eq:lr-change}.
		\State \textbf{if} $t-t_1\ge T_{\min}$ and $\delta_t<\tau_\delta$ \textbf{then break}
		\EndFor
		\State \Return $\boldsymbol\theta$.
	\end{algorithmic}
\end{algorithm}

\subsection{Overall algorithm}\label{subsubsec:lrtfs-overall}
We organize the overall FT solver into two stages, which differ in how the sampling matrix is constructed.

In the first stage, we construct $\mathbf S_j$ from $\widehat\zeta^{(j)}$ using the current cores before updating each core $\mathbf c_j$, allowing the sampling to adapt to the evolving approximation. In the second stage, we define a common sampling distribution $\zeta=\frac{1}{d}\sum_{j=1}^d\widehat\zeta^{(j)}$ using the cores at the end of the first stage and fix a sampling matrix $\mathbf S$ constructed from $\zeta$ so that all subsequent core updates minimize the same sampled objective. Sampling from $\zeta$ can be implemented by first selecting an index $j\in\{1,\ldots,d\}$ uniformly and then drawing a sample from $\widehat\zeta^{(j)}$, without explicitly forming $\zeta$.

To determine when to switch between the two stages and when to terminate the algorithm, we select a fixed monitoring set $\Lambda_0\subset\Lambda$ by uniform sampling and monitor the relative change
\begin{equation}\label{eq:lr-change}
	\delta_t=\frac{\|\mathbf u_{\Lambda_0}^{[t]}-\mathbf u_{\Lambda_0}^{[t-1]}\|_2}{\|\mathbf u_{\Lambda_0}^{[t]}\|_2},
\end{equation}
where $\mathbf u^{[t]}$ denotes the iterate after sweep $t$ and $\mathbf u_{\Lambda_0}^{[t]}$ collects its entries indexed by $\Lambda_0$. The complete procedure is summarized in Algorithm~\ref{alg:lrtfs}.

\section{Theoretical analysis}\label{sec:theory}

This section provides the theoretical analysis of the FT solver. We first establish a solution-error bound. We then analyze the accuracy and sample complexity of the tailored leverage-score sampling and establish convergence guarantees for the developed algorithm. All proofs are given in Appendix~\ref{app:cwr-proofs}.

\subsection{Solution error analysis}\label{subsec:th-approx}

The solution error depends on the approximation error of the kernel-based functional TT representation, which arises from two sources: the TT--SVD truncation error and the kernel interpolation error. We first establish bounds for these two errors in the following lemmas.

\begin{lemma}[TT--SVD truncation error~\cite{Oseledets2011}]
	\label{lem:cwr-tt}
	Let $\mathbf u^\star=\operatorname{vec}(\mathcal U^\star)$ be an exact solution of \eqref{eq:matrix-system}. Let $\mathcal U_{\mathbf r}$ be the TT--SVD approximation of the exact solution tensor $\mathcal U^\star$ with TT ranks at most $\mathbf r=(r_0,\ldots,r_d)$, and let $\mathbf w_{\mathbf r}=\operatorname{vec}(\mathcal U_{\mathbf r})$ be its vectorization. Then
	\(
	\|\mathbf u^\star-\mathbf w_{\mathbf r}\|_\Gamma
	\le \delta_{\mathbf r},
	\)
	where
	\begin{equation}\label{eq:cwr-delta}
		\delta_{\mathbf r}^2
		=\frac1n\sum_{j=1}^{d-1}
		\sum_{k>r_j}
		\sigma_k^2(\mathbf U^\star_{\langle j\rangle}),
	\end{equation}
	and $\mathbf U^\star_{\langle j\rangle}\in\mathbb R^{(N_1\cdots N_j)\times(N_{j+1}\cdots N_d)}$ denotes the $j$th TT unfolding of $\mathcal U^\star$~\cite{Oseledets2011}, with $\sigma_k(\cdot)$ denoting its $k$th largest singular value.
\end{lemma}

Before bounding the kernel interpolation error, we introduce the necessary assumptions and notation. We assume that each kernel $K_j$ in Definition~\ref{def:kftt} is continuous, strictly positive definite, and satisfies $K_j(x,x)=1$ for all $x\in I_j$, with associated RKHS $\mathcal H_j$. Let $K(\mathbf x,\mathbf y)=\prod_{j=1}^d K_j(x_j,y_j)$ be the product kernel with RKHS $\mathcal H_K=\bigotimes_{j=1}^d\mathcal H_j$~\cite{Aronszajn1950}. A TT function is called an RKHS TT function if the entries of its $j$th core belong to $\mathcal H_j$ for each $j=1,\ldots,d$.

\begin{lemma}[Kernel interpolation error]\label{lem:cwr-core}
	Let $u(\mathbf x)=\mathbf H^{(1)}(x_1)\cdots\mathbf H^{(d)}(x_d)$ be an RKHS TT function of ranks at most $\mathbf r$, and let $\widetilde u$ be its minimum-norm kernel interpolant with respect to the product kernel $K$ at $Z=Z_1\times\cdots\times Z_d$, where $Z_j=\{z_{j1},\ldots,z_{jM_j}\}$. Then $\widetilde u|_\Gamma\in\mathcal M_{\mathbf r,\mathbf M}$ and
	\begin{equation}\label{eq:cwr-core-bound}
		\|(u-\widetilde u)|_\Gamma\|_\Gamma
		\le\eta_{\mathbf M}\|u\|_{\mathcal H_K},
	\end{equation}
	where $\eta_{\mathbf M}=\bigl[1-\prod_{j=1}^d\min_{x\in\Gamma_j}\boldsymbol\psi_j(x)^\top\mathbf K_{Z_j}^{-1}\boldsymbol\psi_j(x)\bigr]^{1/2}$, $\boldsymbol\psi_j(x)\in\mathbb R^{M_j}$ is the kernel dictionary vector defined in Proposition~\ref{prop:frame}, and $\mathbf K_{Z_j}\in\mathbb R^{M_j\times M_j}$ is the kernel Gram matrix associated with the centers $Z_j$.
\end{lemma}

Combining the above two lemmas, we establish the following solution-error bound.

\begin{theorem}[Solution-error bound]\label{thm:cwr-error}
	Suppose that $\mathbf A$ is nonsingular, and let $\mathbf u^\star$ be the exact solution of \eqref{eq:matrix-system}. Let $\mathbf w_{\mathbf r}$ be its TT--SVD approximation given in Lemma~\ref{lem:cwr-tt}, and let $v_{\mathbf r}\in\mathcal H_K$ be the minimum-norm kernel interpolant of $\mathbf w_{\mathbf r}$ on $\Gamma$. Then the least-squares problem $\min_{\mathbf u\in\mathcal M_{\mathbf r,\mathbf M}}\|\mathbf A\mathbf u-\mathbf b\|_\Gamma^2$ admits a global minimizer $\overline{\mathbf u}$, and every such minimizer satisfies
	\begin{equation}\label{eq:cwr-final}
		\|\overline{\mathbf u}-\mathbf u^\star\|_\Gamma
		\le\kappa_2(\mathbf A)\bigl(\delta_{\mathbf r}+\eta_{\mathbf M}\|v_{\mathbf r}\|_{\mathcal H_K}\bigr),
	\end{equation}
	where $\kappa_2(\mathbf A)$ is the spectral condition number of $\mathbf A$, and $\delta_{\mathbf r}$ and $\eta_{\mathbf M}$ are defined in Lemmas~\ref{lem:cwr-tt} and~\ref{lem:cwr-core}, respectively.
\end{theorem}

The solution-error bound depends on the TT--SVD truncation error, the kernel interpolation error, and the condition number of $\mathbf A$. The truncation error decreases as the TT ranks increase, while the interpolation factor admits grid-independent upper bounds that tend to zero as the kernel centers become dense~\cite{Wendland2005}. Consequently, for smooth solutions with low-rank structure, this representation enables the FT solver to provide accurate and compact approximations even on finely discretized grids.

\subsection{Sampling error analysis}\label{subsec:th-step}

This subsection analyzes the theoretical properties of the tailored leverage-score sampling strategy. We first establish quasi-optimality conditions for the sampled subproblem and then derive the sample size required to satisfy these conditions with high probability.

\begin{theorem}[Quasi-optimality conditions]\label{thm:sk-core}
	Let $\mathbf c_j^\star$ and $\mathbf c_j^S$ be minimizers of the full and sampled objectives $f_j$ and $f_{S,j}$ for the $j$th core in \eqref{eq:lr-core-problem} and \eqref{eq:lr-sampled-problem}, respectively. Let $\mathbf Q_j$ have orthonormal columns spanning the range of $\mathbf B_j=\mathbf A\boldsymbol\Phi_j$, and set $\boldsymbol\rho_j^\star=n^{-1/2}(\mathbf b-\mathbf B_j\mathbf c_j^\star)$. Suppose that for some $0<\varepsilon<1$ the sampling matrix $\mathbf S$ satisfies
	\begin{enumerate}
		\item[(i)] the column-space embedding condition, i.e., $\|\mathbf Q_j^\top\mathbf S^\top\mathbf S\mathbf Q_j-\mathbf I\|_2\le\tfrac12$;
		\item[(ii)] the residual inner-product condition, i.e., $\|\mathbf Q_j^\top(\mathbf S^\top\mathbf S-\mathbf I)\boldsymbol\rho_j^\star\|_2^2\le\tfrac\varepsilon4\|\boldsymbol\rho_j^\star\|_2^2$.
	\end{enumerate}
	Then
	\begin{equation}\label{eq:sk-local-relative}
		f_j(\mathbf c_j^S)\le(1+\varepsilon)f_j(\mathbf c_j^\star),
		\qquad
		\|\mathbf c_j^S-\mathbf c_j^\star\|_{\mathbf H_j}\le\bigl(2\varepsilon f_j(\mathbf c_j^\star)\bigr)^{1/2},
	\end{equation}
	where $\mathbf H_j=n^{-1}\mathbf B_j^\top\mathbf B_j+\lambda\mathbf I$ and $\|\mathbf v\|_{\mathbf H_j}=(\mathbf v^\top\mathbf H_j\mathbf v)^{1/2}$.
\end{theorem}

We next derive the sample size for these conditions to hold with high probability.

\begin{corollary}[Sample complexity]\label{cor:sk-sample}
	For the linear subproblem \eqref{eq:lr-core-problem} with $\operatorname{rank}(\mathbf B_j)\ge1$, suppose that $\mathbf A$ admits the TT-matrix representation \eqref{eq:lr-tt-matrix}. Let $\zeta^{(j)}$ be the normalized leverage-score distribution of the enlarged frame $\widetilde{\boldsymbol\Phi}_j$ in \eqref{eq:lr-enlarged-frame}, and assume that the approximate sampling distribution $\widehat\zeta^{(j)}$ in \eqref{eq:lr-cell-prob} satisfies
	\begin{equation}\label{eq:sk-approx-lev}
		\widehat\zeta_{\boldsymbol\alpha}^{(j)}
		\ge \gamma_j\zeta_{\boldsymbol\alpha}^{(j)},
		\qquad \boldsymbol\alpha\in\Lambda,
	\end{equation}
	for some $0<\gamma_j\le1$. Let $\mathbf S$ be the sampling matrix in Definition~\ref{def:sampling} generated from $\widehat\zeta^{(j)}$. If $0<\varepsilon,\delta<1$ and
	\begin{equation}\label{eq:sk-embedding-sample}
		m\ge\frac{(R_{j-1}R_j)^2p_j}{\gamma_j}
		\max\!\Big\{12\log\frac{4p_j}{\delta},\ \frac{8}{\varepsilon\delta}\Big\},
	\end{equation}
		where $p_j=r_{j-1}M_jr_j$ is the number of coefficients of the $j$th core and $R_{j-1},R_j$ are the TT-matrix ranks of $\mathbf A$, then, with probability at least $1-\delta$, $\mathbf S$ satisfies conditions (i) and (ii) of Theorem~\ref{thm:sk-core}, and hence the bounds in \eqref{eq:sk-local-relative} hold.
\end{corollary}

The sample size in \eqref{eq:sk-embedding-sample} depends on the number of core coefficients $p_j$, the TT-matrix ranks of $\mathbf A$, and the approximation factor $\gamma_j$ in \eqref{eq:sk-approx-lev}, rather than on the total number of equations $n$. In particular, $p_j=r_{j-1}M_jr_j$ is independent of the grid sizes, whereas the number of unknowns $r_{j-1}N_jr_j$ in a discrete TT core grows with the grid size $N_j$. Consequently, when $p_j$ and the TT-matrix ranks remain bounded and $\gamma_j$ is bounded away from zero, the required sample size does not grow with the grid sizes,
enabling the FT solver to update each core efficiently even on very fine grids.

\subsection{Convergence analysis}
\label{subsec:sk-convergence}

This subsection analyzes the convergence of the sketched alternating least-squares algorithm. With a fixed sampling matrix $\mathbf S$, the algorithm minimizes the sampled objective
\begin{equation}\label{eq:sk-objectives}
	J_S(\boldsymbol\theta)
	=\frac{1}{2n}
	\|\mathbf S(\mathbf A\mathbf u_{\boldsymbol\theta}-\mathbf b)\|_2^2
	+\frac{\lambda}{2}\sum_{j=1}^d\|\mathbf c_j\|_2^2
\end{equation}
via cyclic block coordinate descent over the cores~\cite{Tseng2001,XuYin2013}. Let $\boldsymbol\theta^{[t]}$ denote the core coefficients after the $t$th sweep. We establish the following convergence result.
\begin{theorem}
	\label{thm:sk-convergence}
	Suppose that $\lambda>0$ and each sampled subproblem \eqref{eq:lr-sampled-problem} is solved exactly. For any fixed sampling matrix $\mathbf S$ and any initial point $\boldsymbol\theta^{[0]}$, the iterates satisfy
	\begin{equation}\label{eq:sk-sufficient-decrease}
		J_S(\boldsymbol\theta^{[t]})
		-J_S(\boldsymbol\theta^{[t+1]})
		\ge
		\frac{\lambda}{2}
		\|\boldsymbol\theta^{[t+1]}-\boldsymbol\theta^{[t]}\|_2^2,
		\qquad t\ge0.
	\end{equation}
	Moreover, the sequence has finite length, $\sum_{t=0}^{\infty}\|\boldsymbol\theta^{[t+1]}-\boldsymbol\theta^{[t]}\|_2<\infty$, and converges to a stationary point $\overline{\boldsymbol\theta}$ of $J_S$.
\end{theorem}

\section{Numerical experiments}\label{sec:experiments}

In this section, we evaluate the accuracy, computational efficiency, and scalability of the FT solver. We first compare it with classical and discrete tensor solvers on linear systems of increasing size, and then evaluate its performance on extremely large-scale linear systems arising from different applications.

\subsection{Experimental settings}\label{subsec:exp-settings}

This subsection presents the experimental settings, including the compared methods, evaluation metrics, and implementation details.

\paragraph{Compared methods}
For small-scale linear systems, we compare the FT solver with the conjugate gradient (CG) method~\cite{HestenesStiefel1952}, three classical discrete TT solvers (AMEn~\cite{DolgovSavostyanov2014}, TT-GMRES~\cite{Dolgov2013}, and TT-sGMRES~\cite{BucciPalittaRobol2025}), and the deep neural network (DNN) solver~\cite{GuNg2023}. For extremely large-scale linear systems where classical and discrete tensor solvers are infeasible, we compare the FT solver only with DNN, which also operates on sampled system equations without assembling the full matrix. Unless otherwise specified, all baselines use their default or recommended settings.

\paragraph{Metrics}
We evaluate each method by its accuracy, computation time, and number of fitted parameters. Let $\mathcal T$ denote a test set of $N_{\mathrm{test}}$ grid points selected uniformly across the grid. Let $\widehat{\mathbf u}$ denote the computed solution. For problems with a reference solution $\mathbf u^{\mathrm{ref}}$, we use the discrete $L^2$ and $L^\infty$ errors over $\mathcal T$,
\begin{equation}\label{eq:exp-errors}
	E_{2,\mathcal T}=\Big(\frac{1}{N_{\mathrm{test}}}\sum_{i\in\mathcal T}|\widehat u_i-u_i^{\mathrm{ref}}|^2\Big)^{1/2},\qquad E_{\infty,\mathcal T}=\max_{i\in\mathcal T}|\widehat u_i-u_i^{\mathrm{ref}}|.
\end{equation}
For problems without a reference solution, we instead use the residual over $\mathcal T$,
\begin{equation}\label{eq:exp-residual}
	R_{2,\mathcal T}=\Big(\frac{1}{N_{\mathrm{test}}}\sum_{i\in\mathcal T}|[\mathbf A\widehat{\mathbf u}-\mathbf b]_i|^2\Big)^{1/2}.
\end{equation}
In all experiments, we set $N_{\mathrm{test}}=\min\{10^4,n\}$, where $n$ is the number of grid points. The number of fitted parameters is $\sum_{j=1}^d r_{j-1}M_jr_j$ for the FT solver, and $(L-2)W^2+(d+L)W$ for DNN with depth $L$ and width $W$~\cite{GuNg2023}. For CG and the discrete TT solvers, the parameter count refers to the $n$ entries of the solution vector and the $\sum_{j=1}^d r_{j-1}N_jr_j$ entries of the TT cores, respectively. For extremely large-scale linear systems, we perform ten independent runs with different random seeds, reporting the mean $\pm$ standard deviation for the errors and the mean for the computation time.

\paragraph{Implementation and parameters}
All methods are implemented in Python using NumPy and PyTorch and run in double precision on an NVIDIA GeForce RTX 5070 Ti GPU with an Intel Core Ultra 5 250K Plus CPU and 32 GB of RAM.

We next describe the parameter settings of the FT solver, which include the kernel dictionary, the TT ranks, and the row-sampling batch size. We use the Gaussian kernels $K_j(x,y)=\exp\bigl(-(x-y)^2/(2\ell_j^2)\bigr)$ with $M_j$ equally spaced centers including the endpoints of $I_j$.
The internal TT ranks $r_j$, dictionary sizes $M_j$, and kernel bandwidths $\ell_j$ are uniform across dimensions within each configuration, denoted by $r$, $M$, and $\ell$, respectively. We set $(r,M,\ell)=(3,15,0.8)$ for the Poisson problem, $(3,20,0.3)$ and $(3,20,0.4)$ for the Helmholtz problem with $d=3$ and $d=6$, respectively, $(5,10,0.5)$ for the Riesz problem, and $(3,50,0.02)$ for the overflow queueing model. The batch size is $m=10^4$, except $m=2\times10^4$ for $d=6$. 

\paragraph{Stopping criterion}
The FT solver follows the two-stage iteration of Algorithm~\ref{alg:lrtfs}, with $T_{\max}=40$ in each stage, except $T_{\max}=20$ for the overflow queueing model. We set $\tau_{\mathrm f}=10^{-2}$, $\tau_\delta=10^{-5}$, $T_{\min}=10$, and $|\Lambda_0|=\min\{2000,n\}$.

\subsection{Small-scale linear systems}\label{subsec:disc-small}

This subsection compares the performance of the FT solver with that of existing solvers as the system size increases. We consider the $d$-dimensional Poisson equation with homogeneous Dirichlet boundary conditions,
\begin{equation}\label{eq:exp-poisson}
	\begin{cases}
		-\Delta v(\mathbf{x})=f(\mathbf{x}), & \mathbf{x}\in\Omega=(-1,1)^d,\\
		v(\mathbf{x})=0, & \mathbf{x}\in\partial\Omega.
	\end{cases}
\end{equation}
We discretize the Laplacian using second-order centered finite differences on a uniform tensor-product grid with $N$ interior points per coordinate and mesh spacing $h=2/(N+1)$. The resulting linear system $\mathbf A\mathbf u=\mathbf b$ has $N^d$ unknowns, with the system matrix given by
\begin{equation}\label{eq:exp-poisson-matrix}
	\mathbf A=\sum_{j=1}^{d}\mathbf I_N^{\otimes(j-1)}\otimes\mathbf T_N\otimes\mathbf I_N^{\otimes(d-j)},
	\qquad \mathbf T_N=\frac{1}{h^2}\operatorname{tridiag}(-1,2,-1).
\end{equation}
Here, we take $d=3$ and prescribe the reference solution
\begin{equation}\label{eq:exp-rank-target}
	v(\mathbf{x})=\sum_{a=1}^{3}w_a\prod_{j=1}^{d}\sin(a\pi x_j),
\end{equation}
where $(w_1,w_2,w_3)=(1,0.5,0.25)$. We set $\mathbf u^{\mathrm{ref}}=v|_\Gamma$ and construct $\mathbf b=\mathbf A\mathbf u^{\mathrm{ref}}$, so that $\mathbf u^{\mathrm{ref}}$ is the exact solution of the resulting linear system.
We test $N=512,\allowbreak 1024,\allowbreak 2048,\allowbreak 4096$, corresponding to system sizes from $512^3$ to $4096^3$. We set the relative residual tolerance of CG and the discrete TT solvers to $10^{-8}$. For the FT solver, we use $(r,M,\ell)=(3,30,0.3)$ for all $N$. Following~\cite{GuNg2023}, we multiply the kernel dictionary functions by $1-x_j^2$ to impose the homogeneous Dirichlet boundary conditions. All remaining settings follow subsection~\ref{subsec:exp-settings}.

\begin{table}[htbp]
	\caption{$L^2$ errors, computation times, and parameter counts for the Poisson problem with $d=3$. The symbol -- indicates GPU memory exhaustion.}
	\label{tab:exp-poisson-classical}
	\centering
	\begingroup
	\footnotesize
	\setlength{\tabcolsep}{6pt}
	\renewcommand{\arraystretch}{0.6}
	\begin{tabular}{@{}lcccccc@{}}
		\toprule
		& \multicolumn{3}{c}{$N=512$} & \multicolumn{3}{c}{$N=1024$} \\
		\cmidrule(lr){2-4}\cmidrule(lr){5-7}
		Method & $L^2$ error & Time (s) & Parameters & $L^2$ error & Time (s) & Parameters \\
		\midrule
		CG        & {\boldmath$8.82\mathrm{e}{-12}$} & 2.09          & $1.34\mathrm{e}{+08}$ & --                               & --            & -- \\
		AMEn      & $2.40\mathrm{e}{-09}$            & 4.67          & 7680                  & $8.38\mathrm{e}{-09}$            & 59.07         & 15360 \\
		TT-GMRES  & $2.19\mathrm{e}{-11}$            & 6.26          & 7680                  & $3.64\mathrm{e}{-09}$            & 65.48         & 15360 \\
		TT-sGMRES & $1.42\mathrm{e}{-10}$            & 4.56          & 7680                  & {\boldmath$5.72\mathrm{e}{-10}$} & 69.36         & 15360 \\
		DNN       & $3.68\mathrm{e}{-03}$            & 3539.75       & 41200                 & $3.03\mathrm{e}{-03}$            & 3541.11       & 41200 \\
		FT solver & $2.07\mathrm{e}{-08}$            & \textbf{1.92} & \textbf{450}          & $1.66\mathrm{e}{-08}$            & \textbf{1.93} & \textbf{450} \\
		\midrule
		& \multicolumn{3}{c}{$N=2048$} & \multicolumn{3}{c}{$N=4096$} \\
		\cmidrule(lr){2-4}\cmidrule(lr){5-7}
		Method & $L^2$ error & Time (s) & Parameters & $L^2$ error & Time (s) & Parameters \\
		\midrule
		CG        & --                               & --            & --           & --                               & --            & -- \\
		AMEn      & $4.92\mathrm{e}{-06}$            & 311.46        & 194560       & --                               & --            & -- \\
		TT-GMRES  & $7.84\mathrm{e}{-05}$            & 951.44        & 30720        & --                               & --            & -- \\
		TT-sGMRES & --                               & --            & --           & --                               & --            & -- \\
		DNN       & $2.87\mathrm{e}{-03}$            & 3991.34       & 41200        & $3.75\mathrm{e}{-03}$            & 3653.99       & 41200 \\
		FT solver & {\boldmath$2.92\mathrm{e}{-08}$} & \textbf{1.90} & \textbf{450} & {\boldmath$5.77\mathrm{e}{-08}$} & \textbf{1.99} & \textbf{450} \\
		\bottomrule
	\end{tabular}
	\endgroup
\end{table}

Table~\ref{tab:exp-poisson-classical} reports the performance of all solvers for different system sizes. When feasible for $N\le1024$, CG and the discrete TT solvers achieve smaller errors than the FT solver but require more computation time and parameters. As the system size increases, the computational costs of the discrete TT solvers grow rapidly. At $N=2048$, only AMEn and TT-GMRES remain feasible among these four solvers, and both yield larger errors than the FT solver. At $N=4096$, none of the four solvers completes due to GPU memory limitations. Although DNN remains feasible for all tested system sizes, its $L^2$ errors are of order $10^{-3}$ and its computation time is approximately one hour. In contrast, the FT solver consistently achieves $L^2$ errors of order $10^{-8}$ in less than $2$ seconds with only $450$ coefficients. These results demonstrate that the FT solver remains accurate and efficient as the system size grows beyond the reach of CG and the discrete TT solvers.

\subsection{Extremely large-scale linear systems}\label{subsec:exp-large}

As shown in Table~\ref{tab:exp-poisson-classical}, classical and discrete tensor solvers reach their computational limits as the system size increases, leaving only DNN feasible among the compared methods. We therefore use DNN as the baseline to further evaluate the FT solver on extremely large-scale linear systems arising from diverse applications.

\subsubsection{Poisson equation}\label{subsec:exp-poisson}
We first consider the Poisson problem \eqref{eq:exp-poisson} with the reference solution $v(\mathbf{x})=\prod_{j=1}^{d}\sin(\pi x_j)$. We set $\mathbf u^{\mathrm{ref}}=v|_\Gamma$ and $\mathbf b=\mathbf A\mathbf u^{\mathrm{ref}}$ and impose the boundary conditions as in subsection~\ref{subsec:disc-small}. We test $d=3,6$ with $N=10^2,10^3,10^4$ grid points per coordinate, yielding systems with up to $10^{24}$ unknowns.

As shown in Table~\ref{tab:exp-poisson}, the FT solver consistently outperforms DNN in both accuracy and computational efficiency across all tested configurations. DNN yields $L^2$ errors of order $10^{-5}$--$10^{-4}$ using more than $4\times10^4$ parameters and hours of computation. In contrast, the FT solver achieves $L^2$ errors of order $10^{-9}$--$10^{-8}$ in less than $8$ seconds with only hundreds of coefficients. Moreover, for each fixed $d$, the number of coefficients remains constant and the computation time remains nearly unchanged as the system size increases. Even for the linear system with $10^{24}$ unknowns, the FT solver attains an $L^2$ error of $1.12\times10^{-8}$ in $6.07$ seconds using only $630$ coefficients.

\begin{table}[htbp]
	\caption{$L^2$ and $L^\infty$ errors, computation times, and parameter counts for the Poisson problem.}
	\label{tab:exp-poisson}
	\centering
	\begingroup
	\footnotesize
	\setlength{\tabcolsep}{3.2pt}
	\renewcommand{\arraystretch}{0.9}
	\begin{tabular}{@{}lcccccc@{}}
		\toprule
		Method & $d$ & $N$ & $L^2$ error & $L^\infty$ error & Time (s) & Parameters \\
		\midrule
		\multirow{6}{*}{DNN}
		& \multirow{3}{*}{3} & 100 & $5.47\mathrm{e}{-05}\pm1.57\mathrm{e}{-05}$ & $1.78\mathrm{e}{-04}\pm4.23\mathrm{e}{-05}$ & 3605.26 & 41200 \\
		& & 1000 & $4.73\mathrm{e}{-05}\pm1.24\mathrm{e}{-05}$ & $1.69\mathrm{e}{-04}\pm3.36\mathrm{e}{-05}$ & 3590.45 & 41200 \\
		& & 10000 & $5.01\mathrm{e}{-05}\pm1.98\mathrm{e}{-05}$ & $1.74\mathrm{e}{-04}\pm4.15\mathrm{e}{-05}$ & 3588.52 & 41200 \\
		\addlinespace[3pt]
		& \multirow{3}{*}{6} & 100 & $7.83\mathrm{e}{-04}\pm3.80\mathrm{e}{-05}$ & $4.76\mathrm{e}{-03}\pm3.72\mathrm{e}{-04}$ & 8631.37 & 41800 \\
		& & 1000 & $7.75\mathrm{e}{-04}\pm5.77\mathrm{e}{-05}$ & $4.80\mathrm{e}{-03}\pm4.69\mathrm{e}{-04}$ & 8617.87 & 41800 \\
		& & 10000 & $7.80\mathrm{e}{-04}\pm5.52\mathrm{e}{-05}$ & $5.00\mathrm{e}{-03}\pm2.00\mathrm{e}{-04}$ & 8600.45 & 41800 \\
		\midrule
		\multirow{6}{*}{FT solver}
		& \multirow{3}{*}{3} & 100 & {\boldmath$2.08\mathrm{e}{-09}\pm7.64\mathrm{e}{-11}$} & {\boldmath$1.18\mathrm{e}{-08}\pm9.29\mathrm{e}{-10}$} & \textbf{0.84} & \textbf{225} \\
		& & 1000 & {\boldmath$2.58\mathrm{e}{-09}\pm1.99\mathrm{e}{-10}$} & {\boldmath$1.42\mathrm{e}{-08}\pm1.28\mathrm{e}{-09}$} & \textbf{0.74} & \textbf{225} \\
		& & 10000 & {\boldmath$2.40\mathrm{e}{-08}\pm6.19\mathrm{e}{-10}$} & {\boldmath$1.33\mathrm{e}{-07}\pm1.30\mathrm{e}{-08}$} & \textbf{0.92} & \textbf{225} \\
		\addlinespace[3pt]
		& \multirow{3}{*}{6} & 100 & {\boldmath$1.03\mathrm{e}{-09}\pm1.81\mathrm{e}{-10}$} & {\boldmath$9.82\mathrm{e}{-09}\pm1.83\mathrm{e}{-09}$} & \textbf{7.07} & \textbf{630} \\
		& & 1000 & {\boldmath$1.14\mathrm{e}{-09}\pm3.94\mathrm{e}{-11}$} & {\boldmath$1.21\mathrm{e}{-08}\pm1.07\mathrm{e}{-09}$} & \textbf{6.91} & \textbf{630} \\
		& & 10000 & {\boldmath$1.12\mathrm{e}{-08}\pm3.12\mathrm{e}{-10}$} & {\boldmath$1.23\mathrm{e}{-07}\pm1.99\mathrm{e}{-08}$} & \textbf{6.07} & \textbf{630} \\
		\bottomrule
	\end{tabular}
	\endgroup
\end{table}

\subsubsection{Helmholtz equation}\label{subsec:exp-helmholtz}

To further evaluate the performance of the FT solver on problems with more oscillatory solutions, we consider the $d$-dimensional Helmholtz equation with homogeneous Dirichlet boundary conditions,
\begin{equation}\label{eq:exp-helmholtz}
	\begin{cases}
		\Delta v(\mathbf{x})+\kappa_H^2v(\mathbf{x})=q(\mathbf{x}), & \mathbf{x}\in\Omega=(-1,1)^d,\\
		v(\mathbf{x})=0, & \mathbf{x}\in\partial\Omega,
	\end{cases}
\end{equation}
where $\kappa_H$ denotes the wavenumber. Using the same finite-difference discretization as in the Poisson problem, we obtain the system matrix $\mathbf A_H=\kappa_H^2\mathbf I-\mathbf A_P$, where $\mathbf A_P$ is the discrete Poisson matrix defined in \eqref{eq:exp-poisson-matrix}.
We set $\kappa_H=1$ and prescribe the reference solution $v(\mathbf{x})=\prod_{j=1}^{d}\sin(a_j\pi x_j)$, where $\mathbf a=(4,4,3)$ for $d=3$ and $\mathbf a=(4,4,3,4,4,3)$ for $d=6$. We set $\mathbf u^{\mathrm{ref}}=v|_\Gamma$ and construct the right-hand side $\mathbf b=\mathbf A_H\mathbf u^{\mathrm{ref}}$. As in the Poisson experiments, we multiply the kernel dictionary functions by $1-x_j^2$ and test $d=3,6$ with $N=10^2,10^3,10^4$.

Table~\ref{tab:exp-helmholtz} shows that both solvers yield larger errors than in the Poisson experiments. DNN achieves $L^2$ errors of order $10^{-2}$ for $d=3$ and $10^{-1}$ for $d=6$, with computation times of approximately $50$ and $110$ minutes, respectively. In contrast, the FT solver achieves $L^2$ errors of order $10^{-7}$--$10^{-6}$ in less than $17$ seconds using only $300$ and $840$ coefficients for $d=3$ and $d=6$, respectively. Moreover, for each fixed $d$, the number of coefficients remains constant and the computation time varies only slightly as the system size increases. These results demonstrate that the FT solver remains accurate and efficient for extremely large-scale linear systems with more oscillatory solutions.

\begin{table}[htbp]
	\caption{$L^2$ and $L^\infty$ errors, computation times, and parameter counts for the Helmholtz problem.}
	\label{tab:exp-helmholtz}
	\centering
	\begingroup
	\footnotesize
	\setlength{\tabcolsep}{3.2pt}
	\renewcommand{\arraystretch}{0.9}
	\begin{tabular}{@{}lcccccc@{}}
		\toprule
		Method & $d$ & $N$ & $L^2$ error & $L^\infty$ error & Time (s) & Parameters \\
		\midrule
		\multirow{6}{*}{DNN}
		& \multirow{3}{*}{3} & 100 & $2.40\mathrm{e}{-02}\pm4.34\mathrm{e}{-03}$ & $1.08\mathrm{e}{-01}\pm1.85\mathrm{e}{-02}$ & 2976.80 & 41200 \\
		& & 1000 & $2.41\mathrm{e}{-02}\pm5.53\mathrm{e}{-03}$ & $1.02\mathrm{e}{-01}\pm2.39\mathrm{e}{-02}$ & 2979.90 & 41200 \\
		& & 10000 & $2.34\mathrm{e}{-02}\pm4.12\mathrm{e}{-03}$ & $1.06\mathrm{e}{-01}\pm2.02\mathrm{e}{-02}$ & 2970.14 & 41200 \\
		\addlinespace[3pt]
		& \multirow{3}{*}{6} & 100 & $1.28\mathrm{e}{-01}\pm6.33\mathrm{e}{-06}$ & $8.28\mathrm{e}{-01}\pm9.98\mathrm{e}{-05}$ & 6630.15 & 41800 \\
		& & 1000 & $1.25\mathrm{e}{-01}\pm3.12\mathrm{e}{-04}$ & $8.32\mathrm{e}{-01}\pm1.72\mathrm{e}{-04}$ & 6638.27 & 41800 \\
		& & 10000 & $1.25\mathrm{e}{-01}\pm9.41\mathrm{e}{-04}$ & $8.39\mathrm{e}{-01}\pm1.31\mathrm{e}{-02}$ & 6609.49 & 41800 \\
		\midrule
		\multirow{6}{*}{FT solver}
		& \multirow{3}{*}{3} & 100 & {\boldmath$9.92\mathrm{e}{-07}\pm4.26\mathrm{e}{-08}$} & {\boldmath$7.30\mathrm{e}{-06}\pm2.31\mathrm{e}{-06}$} & \textbf{1.10} & \textbf{300} \\
		& & 1000 & {\boldmath$1.12\mathrm{e}{-06}\pm3.41\mathrm{e}{-08}$} & {\boldmath$5.88\mathrm{e}{-06}\pm8.67\mathrm{e}{-07}$} & \textbf{1.09} & \textbf{300} \\
		& & 10000 & {\boldmath$3.05\mathrm{e}{-06}\pm5.92\mathrm{e}{-07}$} & {\boldmath$2.27\mathrm{e}{-05}\pm4.58\mathrm{e}{-06}$} & \textbf{1.13} & \textbf{300} \\
		\addlinespace[3pt]
		& \multirow{3}{*}{6} & 100 & {\boldmath$8.58\mathrm{e}{-06}\pm1.61\mathrm{e}{-07}$} & {\boldmath$9.22\mathrm{e}{-05}\pm9.03\mathrm{e}{-06}$} & \textbf{14.77} & \textbf{840} \\
		& & 1000 & {\boldmath$9.50\mathrm{e}{-06}\pm1.24\mathrm{e}{-07}$} & {\boldmath$1.02\mathrm{e}{-04}\pm1.23\mathrm{e}{-05}$} & \textbf{15.71} & \textbf{840} \\
		& & 10000 & {\boldmath$9.47\mathrm{e}{-06}\pm1.23\mathrm{e}{-07}$} & {\boldmath$1.08\mathrm{e}{-04}\pm1.43\mathrm{e}{-05}$} & \textbf{16.86} & \textbf{840} \\
		\bottomrule
	\end{tabular}
	\endgroup
\end{table}

\subsubsection{Riesz fractional diffusion equation}\label{subsec:exp-riesz}

We further investigate the performance of the FT solver for linear systems arising from nonlocal operators using the $d$-dimensional Riesz fractional diffusion equation,
\begin{equation}\label{eq:exp-riesz}
	-\sum_{j=1}^{d}\chi_j\frac{\partial^{\nu_j}v}{\partial|x_j|^{\nu_j}}=y(\mathbf{x}),\qquad \mathbf{x}\in\Omega=(-1,1)^d,
\end{equation}
where $\chi_j>0$ and $1<\nu_j<2$ denote the diffusion coefficients and fractional orders, respectively, and $\partial^{\nu_j}/\partial|x_j|^{\nu_j}$ is the Riesz fractional derivative. Following~\cite{GuNg2023}, we set $\chi_j=1$ and $\nu_j=1.5$ for $j=1,\ldots,d$ and discretize the fractional derivatives using their finite-difference scheme. The resulting system matrix $\mathbf A$ is a Kronecker sum of dense Toeplitz matrices. We prescribe the reference solution $v(\mathbf{x})=\sin\bigl(\sum_{j=1}^{d}x_j\bigr)$, set $\mathbf u^{\mathrm{ref}}=v|_\Gamma$, and construct the right-hand side $\mathbf b=\mathbf A\mathbf u^{\mathrm{ref}}$. We test $d=5,10$ with $N=10$, yielding linear systems with $10^5$ and $10^{10}$ unknowns, respectively.

As shown in Table~\ref{tab:exp-riesz}, DNN yields $L^2$ errors of order $10^{-4}$--$10^{-3}$ and requires approximately $4$ and $7$ hours for $d=5$ and $d=10$, respectively. The dense Toeplitz blocks of the system matrix contribute to the high computational cost of repeated residual evaluations during network training. In contrast, the FT solver achieves $L^2$ errors of order $10^{-13}$--$10^{-11}$ in less than $16$ seconds using only $850$ and $2100$ coefficients for $d=5$ and $d=10$, respectively. Compared with DNN, the FT solver reduces the $L^2$ errors by more than eight orders of magnitude and the computation times by more than three orders of magnitude. These results demonstrate that the FT solver remains accurate and efficient for linear systems arising from nonlocal operators.

\begin{table}[htbp]
	\caption{$L^2$ and $L^\infty$ errors, computation times, and parameter counts for the Riesz fractional diffusion problem.}
	\vspace{-0.3cm}
	\label{tab:exp-riesz}
	\centering
	\begingroup
	\footnotesize
	\setlength{\tabcolsep}{3.2pt}
	\renewcommand{\arraystretch}{1.15}
	\begin{tabular}{@{}lcccccc@{}}
		\toprule
		Method & $d$ & $N$ & $L^2$ error & $L^\infty$ error & Time (s) & Parameters \\
		\midrule
		\multirow{2}{*}{DNN}
		& 5 & 10 & $6.28\mathrm{e}{-04}\pm6.25\mathrm{e}{-05}$ & $2.33\mathrm{e}{-03}\pm2.53\mathrm{e}{-04}$ & 14247.92 & 41600 \\
		& 10 & 10 & $1.45\mathrm{e}{-03}\pm5.51\mathrm{e}{-04}$ & $8.53\mathrm{e}{-03}\pm7.16\mathrm{e}{-03}$ & 25673.70 & 11300 \\
		\midrule
		\multirow{2}{*}{FT solver}
		& 5 & 10 & {\boldmath$2.06\mathrm{e}{-13}\pm1.33\mathrm{e}{-13}$} & {\boldmath$7.18\mathrm{e}{-13}\pm4.41\mathrm{e}{-13}$} & \textbf{4.01} & \textbf{850} \\
		& 10 & 10 & {\boldmath$1.32\mathrm{e}{-11}\pm2.23\mathrm{e}{-11}$} & {\boldmath$5.89\mathrm{e}{-11}\pm9.52\mathrm{e}{-11}$} & \textbf{15.20} & \textbf{2100} \\
		\bottomrule
	\end{tabular}
	\endgroup
	\vspace{-0.3cm}
\end{table}

\subsubsection{Overflow queueing model}\label{subsec:exp-overflow}

Beyond partial differential equations (PDEs), we consider the overflow queueing model~\cite{Chan1987}, which arises from the steady-state analysis of stochastic queueing networks. For $d$ queues with $N$ states each, the steady-state problem is formulated as
\begin{equation}\label{eq:exp-overflow}
	\mathbf Q\mathbf u=\mathbf 0,\qquad
	\mathbf Q=\mathbf A+\mathbf R,\qquad
	u(\mathbf{x}_0)=1,
\end{equation}
where $\mathbf u\in\mathbb R^{N^d}$ and its entry $u_{\boldsymbol\alpha}$ is proportional to the joint steady-state probability of the queues containing $(\alpha_1-1,\ldots,\alpha_d-1)$ customers. The matrix $\mathbf A$ describes arrivals and services within individual queues and has the Kronecker-sum structure
\begin{equation}\label{eq:exp-overflow-A}
	\begin{gathered}
	\mathbf A=\sum_{j=1}^{d}\mathbf I_N^{\otimes(d-j)}\otimes\mathbf T_j\otimes\mathbf I_N^{\otimes(j-1)},\\
	\mathbf T_j=\begin{pmatrix}
		\lambda_j & -\mu_j & & & & \\
		-\lambda_j & \lambda_j+\mu_j & -2\mu_j & & & \\
		& \ddots & \ddots & \ddots & & \\
		& & -\lambda_j & \lambda_j+s_j\mu_j & -s_j\mu_j & \\
		& & & \ddots & \ddots & \ddots \\
		& & & & -\lambda_j & s_j\mu_j
	\end{pmatrix}\in\mathbb R^{N\times N},
	\end{gathered}
\end{equation}
where $\lambda_j$, $\mu_j$, and $s_j$ denote the arrival rate, service rate per server, and number of servers of the $j$th queue, respectively. The matrix $\mathbf R=\sum_{p\ne q}\mathbf R_{pq}$ describes overflow from full queues to other queues, with $\mathbf R_{pq}=\bigotimes_{k=d}^{1}(\mathbf e_N\mathbf e_N^\top)^{\delta_{pk}}\mathbf R_p^{\delta_{qk}}$ and $\mathbf R_p=\lambda_p(\mathbf I_N-\mathbf e_N\mathbf e_N^\top-\mathbf L_N)$, where $\mathbf e_N$ is the $N$th unit vector in $\mathbb R^N$, $\mathbf L_N$ is the lower shift matrix with ones on the subdiagonal, and $\delta_{pk}$ is the Kronecker delta. Since $\mathbf Q$ has a one-dimensional null space~\cite{Chan1987}, the point-value condition $u(\mathbf x_0)=1$ fixes the scale of the stationary vector.

Following~\cite{GuNg2023}, we set $\lambda_j=0.01$, $s_j=8j$, and $\mu_j=(\lambda_j+(N-1)^{-1})/s_j$, and use the auxiliary domain $[0,1]^d$. We test $d=3,6$ and $N=100$, yielding linear systems with $10^6$ and $10^{12}$ unknowns, respectively. We take $\mathbf x_0$ to be the grid point with multi-index $(s_1/2,\ldots,s_d/2)$. By Proposition~\ref{prop:frame}, the point-value condition is linear in each core coefficient vector when the other cores are fixed. We therefore impose it as a linear equality constraint in each sampled subproblem.

\begin{table}[t]
	\caption{Residuals, point-constraint defects, computation times, and parameter counts for the overflow queueing model. }
	\vspace{-0.3cm}
\label{tab:exp-overflow}
\centering
\footnotesize
\setlength{\tabcolsep}{3.2pt}
\renewcommand{\arraystretch}{1.15}
\begin{tabular}{@{}lcccccc@{}}
	\toprule
	Method & $d$ & $N$ & Residual & $E_{\mathrm{pin}}$ & Time (s) & Parameters \\
	\midrule
	\multirow{2}{*}{DNN}
	& 3 & 100 & $4.80\mathrm{e}{-04}\pm1.78\mathrm{e}{-05}$ & $3.17\mathrm{e}{-05}\pm5.28\mathrm{e}{-05}$ & 4634.88 & 41200 \\
	& 6 & 100 & $7.42\mathrm{e}{-04}\pm1.50\mathrm{e}{-05}$ & $4.67\mathrm{e}{-06}\pm7.83\mathrm{e}{-06}$ & 10911.48 & 41800 \\
	\midrule
	\multirow{2}{*}{FT solver}
	& 3 & 100 & {\boldmath$9.98\mathrm{e}{-06}\pm1.98\mathrm{e}{-06}$} & {\boldmath$4.32\mathrm{e}{-11}\pm9.90\mathrm{e}{-11}$} & \textbf{12.72} & \textbf{750} \\
	& 6 & 100 & {\boldmath$2.58\mathrm{e}{-05}\pm1.73\mathrm{e}{-05}$} & {\boldmath$1.17\mathrm{e}{-11}\pm2.28\mathrm{e}{-11}$} & \textbf{74.80} & \textbf{2100} \\
	\bottomrule
\end{tabular}
\end{table}

\begin{figure}[htbp]
	\centering
	\includegraphics[width=0.8\linewidth]{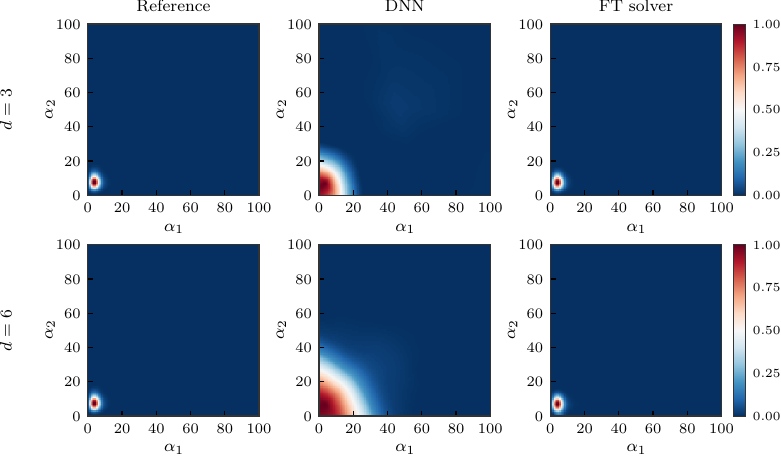}%
	\caption{Reference, DNN, and FT solver solutions on the $(\alpha_1,\alpha_2)$ plane through $\mathbf x_0$ of the overflow queueing model for $d=3$ (top) and $d=6$ (bottom). All panels use the same color scale.}
	\label{fig:exp-overflow}
	\vspace{-0.3cm}
\end{figure}

Since an exact reference solution is unavailable, we evaluate the residual of $\mathbf Q\mathbf u=\mathbf 0$ as in \eqref{eq:exp-residual} and the point-constraint defect $E_{\mathrm{pin}}=|\widehat u(\mathbf x_0)-1|$. As shown in Table~\ref{tab:exp-overflow}, DNN enforces the point-value condition through a penalty term and yields residuals of order $10^{-4}$ and constraint defects of order $10^{-6}$--$10^{-5}$. In contrast, the FT solver satisfies the point-value condition with defects of order $10^{-11}$ and achieves residuals of order $10^{-5}$. Moreover, the FT solver requires only $12.72$ and $74.80$ seconds for $d=3$ and $d=6$, respectively, whereas DNN requires approximately $1.3$ and $3.0$ hours. 
These results demonstrate the applicability of the FT solver to singular linear systems with additional constraints beyond PDE applications.

To further examine the computed solutions, we construct a reference approximation by taking the product of the stationary distributions of the individual queues without overflow. This approximation is motivated by the small stationary probabilities of full queues under the chosen parameters. Figure~\ref{fig:exp-overflow} compares the computed solutions with the reference approximation on the $(\alpha_1,\alpha_2)$ plane through $\mathbf x_0$. The FT solver closely reproduces the localized peaks of the reference approximation, whereas DNN produces much broader peaks. This visual comparison further illustrates the ability of the FT solver to capture localized solution structures.

\section{Discussion}\label{sec:discussion}

In this section, we provide further discussion of the proposed FT solver. Specifically, we examine the influence of sampling, the sensitivity to key parameters, and the convergence behavior.

\subsection{Influence of sampling}\label{subsec:disc-sampling}

This subsection examines the influence of sampling on the performance of the FT solver. We consider the overflow queueing model in subsection~\ref{subsec:exp-overflow} with $d=3,6$ and compare three variants: no sampling, uniform sampling, and tailored leverage-score sampling. Other settings follow subsection~\ref{subsec:exp-settings}.

As shown in Table~\ref{tab:disc-sampling}, all feasible variants yield solutions that satisfy the point-value condition with mean defects below $10^{-10}$. 
Without sampling, the FT solver takes about $39$ times longer to reach a comparable residual for $d=3$ and runs out of memory for $d=6$.
Between the two sampling strategies, leverage-score sampling reduces the residuals from order $10^{-4}$--$10^{-3}$ to $10^{-5}$ at comparable computation times.

\begin{figure}[htbp]
	\vspace{-0.3cm}
	\centering
	\includegraphics[width=\linewidth]{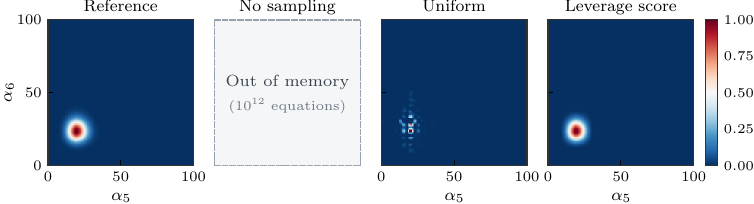}%
	\vspace{-0.6cm}
	\caption{Reference approximation and FT solver results under different sampling settings for the overflow queueing model with $d=6$ on the $(\alpha_5,\alpha_6)$ plane through $\mathbf x_0$.}
	\label{fig:disc-sampling}
\end{figure}

To further illustrate the influence of sampling, Figure~\ref{fig:disc-sampling} compares the computed solutions with the reference approximation on the $(\alpha_5,\alpha_6)$ plane through $\mathbf x_0$ for $d=6$. Without sampling, no solution is obtained due to memory exhaustion. Uniform sampling produces an overly concentrated peak with local artifacts, whereas leverage-score sampling closely captures the localized structure of the reference approximation.
This contrast arises because uniform sampling selects too few equations near the peak, whereas the tailored sampling strategy exploits the structures of the system matrix and the current approximation to select more informative equations. These results highlight the effectiveness of the tailored leverage-score sampling strategy for problems with localized solutions.

\begin{table}[htbp]
	\caption{Residuals, point-constraint defects, and computation times of the FT solver under different sampling strategies for the overflow queueing model. The symbol -- indicates memory exhaustion.}
	\label{tab:disc-sampling}
	\centering
	\begingroup
	\footnotesize
	\setlength{\tabcolsep}{6pt}
	\renewcommand{\arraystretch}{1}
	\begin{tabular}{@{}llccc@{}}
		\toprule
		Sampling & $d$ & Residual & $E_{\mathrm{pin}}$ & Time (s) \\
		\midrule
		\multirow{2}{*}{No sampling} & 3 & $8.03\mathrm{e}{-06}\pm6.08\mathrm{e}{-13}$ & $5.11\mathrm{e}{-16}\pm5.54\mathrm{e}{-16}$ & 492.64 \\
		& 6 & -- & -- & -- \\
		\addlinespace[3pt]
		\multirow{2}{*}{Uniform} & 3 & $4.58\mathrm{e}{-04}\pm2.26\mathrm{e}{-04}$ & $2.63\mathrm{e}{-13}\pm6.99\mathrm{e}{-13}$ & 11.37 \\
		& 6 & $1.48\mathrm{e}{-03}\pm1.12\mathrm{e}{-03}$ & $1.44\mathrm{e}{-14}\pm1.98\mathrm{e}{-14}$ & 60.46 \\
		\addlinespace[3pt]
		\multirow{2}{*}{Leverage score} & 3 & $9.98\mathrm{e}{-06}\pm1.98\mathrm{e}{-06}$ & $4.32\mathrm{e}{-11}\pm9.90\mathrm{e}{-11}$ & 12.72 \\
		& 6 & $2.58\mathrm{e}{-05}\pm1.73\mathrm{e}{-05}$ & $1.17\mathrm{e}{-11}\pm2.28\mathrm{e}{-11}$ & 74.80 \\
		\bottomrule
	\end{tabular}
	\endgroup
\end{table}

\subsection{Sensitivity to key parameters}\label{subsec:disc-parameters}

This subsection analyzes the sensitivity of the FT solver to key parameters and provides their recommended ranges. The key parameters include the dictionary size $M$, the TT rank $r$, and the batch size $m$.

\begin{figure}[htbp]
	\centering
	\includegraphics[width=1.0\linewidth]{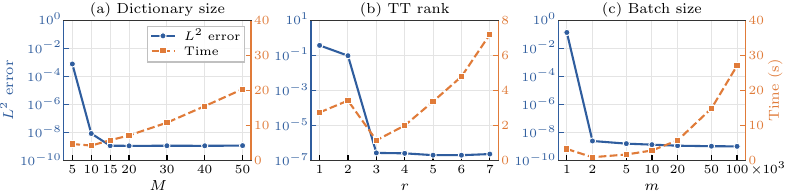}%
	\vspace{-0.7cm}
	\caption{Influence of (a) dictionary size, (b) TT rank, and (c) batch size on the $L^2$ error and computation time of the FT solver for the Poisson problem.}
	\label{fig:exp-parameters}
\end{figure}

These experiments are conducted on the Poisson problem with $N=1000$. To examine the influence of $M$ and $m$, we use the reference solution in subsection~\ref{subsec:exp-poisson} with $d=6$ and separately vary $M\in\{5,10,15,20,30,40,50\}$ and $m\in\{10^3,2\times10^3,5\times10^3,10^4,2\times10^4,5\times10^4,10^5\}$. To examine the influence of $r$, we use the rank-three reference solution \eqref{eq:exp-rank-target} with $d=3$, $M=20$, and $\ell=0.3$, and vary $r\in\{1,\ldots,7\}$. All other settings follow subsection~\ref{subsec:exp-settings}. Figure~\ref{fig:exp-parameters} reports the resulting $L^2$ errors and computation times.

As shown in Figure~\ref{fig:exp-parameters}(a), increasing $M$ from $5$ to $10$ sharply reduces the $L^2$ error because the kernel dictionary becomes rich enough to represent the solution. Further increasing $M$ brings little gain in accuracy while increasing the computation time. Therefore, we recommend selecting $M$ from $\{10,15,20\}$ for smooth solutions. In Figure~\ref{fig:exp-parameters}(b), the error drops rapidly once $r$ reaches the target rank $r=3$. For larger ranks, the accuracy remains robust while the computation time increases. Thus, the TT rank should be chosen to match the solution rank. For the batch size $m$ in Figure~\ref{fig:exp-parameters}(c), small values ($m<2\times 10^3$) yield large $L^2$ errors of order $10^{-1}$ because too few sampled equations are used to determine the core updates accurately. Once $m\ge 5\times 10^3$, the FT solver achieves consistently low errors while the computation time grows with $m$. We therefore recommend $m\in\{10^4,2\times 10^4\}$ to balance accuracy and efficiency.

\subsection{Convergence behavior}\label{subsec:disc-convergence}

\begin{figure}[htbp]
	\centering
	\includegraphics[width=0.8\linewidth]{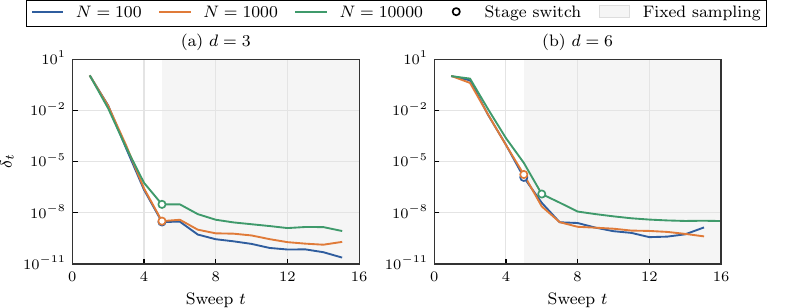}%
	\caption{Relative change $\delta_t$ during the resampling and fixed-sampling stages for the Poisson problem with different system sizes. Open circles mark the stage switch, and shaded regions indicate the fixed-sampling stage.}
	\label{fig:exp-iteration}
\end{figure}

This subsection examines the convergence behavior of the developed algorithm. The Poisson problem in subsection~\ref{subsec:exp-poisson} with $d=3,6$ and $N=100,1000,10000$ is used in this experiment. All settings follow subsection~\ref{subsec:exp-settings}. Figure~\ref{fig:exp-iteration} shows the relative change $\delta_t$ defined in \eqref{eq:lr-change} over successive sweeps.

As shown in Figure~\ref{fig:exp-iteration}, the algorithm enters the fixed-sampling stage after five sweeps for $d=3$ and five to six sweeps for $d=6$. During this stage, $\delta_t$ continues to decrease and falls below $10^{-8}$, with the algorithm terminating after $15$--$16$ sweeps in total. This behavior is consistent with the convergence analysis in Theorem~\ref{thm:sk-convergence}. Moreover, for each fixed $d$, the iteration histories exhibit similar decay patterns across different system sizes, indicating that the convergence behavior of the developed algorithm is robust with respect to the system size.

\section{Conclusion}\label{sec:conclusion}

In this paper, we proposed a functional tensor solver (FT solver) for extremely large-scale linear systems. The key idea is to represent the solution as a continuous low-rank tensor function via a kernel-based functional TT representation, decoupling the number of coefficients from the grid sizes. To determine these coefficients efficiently, we developed a sketched alternating least-squares algorithm with a tailored leverage-score sampling strategy, reducing each core update to a small sampled least-squares problem. Theoretically, we established a solution-error bound for the proposed FT solver and provided quasi-optimality and convergence guarantees for the developed algorithm under mild conditions.

Numerical experiments on Poisson, Helmholtz, Riesz fractional diffusion, and overflow queueing problems demonstrated the accuracy, efficiency, and scalability of the FT solver. It remained effective beyond the reach of classical and discrete TT solvers and outperformed DNN on extremely large-scale systems. In particular, for the $10^{24}$-unknown Poisson problem, it achieved a mean $L^2$ error of $1.12\times10^{-8}$ in $6.07$ seconds using only $630$ coefficients. Further studies confirmed the benefit of tailored leverage-score sampling for localized solutions and the robustness of convergence with respect to the system size. Future work will focus on the adaptive selection of dictionary sizes and TT ranks for problems with more complex solution structures.

\FloatBarrier
\appendix

\section{\texorpdfstring{Proofs for sections~\ref{sec:lrtfs} and~\ref{sec:theory}}{Proofs for sections 4 and 5}}\label{app:cwr-proofs}

This appendix provides complete proofs of Proposition~\ref{prop:enlarged-frame} in section~\ref{sec:lrtfs} and the theoretical results in section~\ref{sec:theory}. The proofs are organized into four subsections corresponding to the factorized sampling distribution, the solution error analysis, the sampling error analysis, and the convergence analysis.

\subsection{\texorpdfstring{Proof for section~\ref{sec:lrtfs}}{Proof for section 4}}\label{app:lrtfs}

\begin{proof}[Proof of Proposition~\ref{prop:enlarged-frame}]
	We first prove $\operatorname{range}(\mathbf B_j)\subseteq\operatorname{range}(\widetilde{\boldsymbol\Phi}_j)$. Fix all cores except the $j$th core. For any $\mathbf c_j\in\mathbb R^{p_j}$, let $\mathbf u=\boldsymbol\Phi_j\mathbf c_j$. By Proposition~\ref{prop:frame}, we have $u_{\boldsymbol\beta}=\mathbf G^{(1)}(x_{1,\beta_1})\cdots\mathbf G^{(d)}(x_{d,\beta_d})$. Using the TT-matrix representation \eqref{eq:lr-tt-matrix}, the core definition \eqref{eq:lr-au-cores}, and the mixed-product property, we obtain
	\begin{align*}
		(\mathbf B_j\mathbf c_j)_{\boldsymbol\alpha}
		=\sum_{\boldsymbol\beta\in\Lambda}\mathbf A(\boldsymbol\alpha,\boldsymbol\beta)u_{\boldsymbol\beta}
		&=\sum_{\boldsymbol\beta\in\Lambda}\prod_{k=1}^d\bigl(\mathbf A^{(k)}(\alpha_k,\beta_k)\otimes\mathbf G^{(k)}(x_{k,\beta_k})\bigr)\\
		&=\widetilde{\mathbf G}^{(1)}(\alpha_1)\cdots\widetilde{\mathbf G}^{(d)}(\alpha_d)
		=\widetilde{\mathbf L}_j(\boldsymbol\alpha_{<j})\,\widetilde{\mathbf G}^{(j)}(\alpha_j)\,\widetilde{\mathbf R}_j(\boldsymbol\alpha_{>j}).
	\end{align*}
	Combining \eqref{eq:lr-cores} and \eqref{eq:lr-au-cores} gives
	\[
		\widetilde{\mathbf G}^{(j)}(\alpha_j)
		=\sum_{i=1}^{M_j}\Bigl(\sum_{\beta_j=1}^{N_j}\mathbf A^{(j)}(\alpha_j,\beta_j)\psi_i^{(j)}(x_{j,\beta_j})\Bigr)\otimes\mathbf C_i^{(j)}
		=\sum_{\ell}\widetilde\psi_{j,\ell}(\alpha_j)\,\widetilde{\mathbf C}_\ell^{(j)},
	\]
	where $\widetilde\psi_{j,\ell}(\alpha_j)$ is the $\ell$th entry of $\widetilde{\boldsymbol\psi}_j(\alpha_j)$ and the coefficient matrices $\widetilde{\mathbf C}_\ell^{(j)}$ depend only on $\mathbf c_j$. The second equality holds because $\widetilde{\boldsymbol\psi}_j(\alpha_j)$ collects all entries of the matrices in parentheses.
	Applying the same vectorization as in Proposition~\ref{prop:frame}, we obtain
	\[
		\mathbf B_j\mathbf c_j=\widetilde{\boldsymbol\Phi}_j\widetilde{\mathbf c}_j
	\]
	for some vector $\widetilde{\mathbf c}_j$. Since $\mathbf c_j$ is arbitrary, we conclude that $\operatorname{range}(\mathbf B_j)\subseteq\operatorname{range}(\widetilde{\boldsymbol\Phi}_j)$.

	We next prove \eqref{eq:lr-leverage-product}, assuming that $\widetilde{\boldsymbol\Phi}_j$ has positive rank. Let $\mathbf F_{\mathrm L}$, $\mathbf F_\psi$, and $\mathbf F_{\mathrm R}$ be the matrices with rows $\widetilde{\mathbf L}_j(\boldsymbol\alpha_{<j})$, $\widetilde{\boldsymbol\psi}_j(\alpha_j)^\top$, and $\widetilde{\mathbf R}_j(\boldsymbol\alpha_{>j})^\top$, respectively, ordered as in Definition~\ref{def:vec}. By \eqref{eq:lr-enlarged-frame}, we have
	\[
		\widetilde{\boldsymbol\Phi}_j=\mathbf F_{\mathrm R}\otimes\mathbf F_\psi\otimes\mathbf F_{\mathrm L}.
	\]
	For each $\mathrm X\in\{\mathrm L,\psi,\mathrm R\}$, let $t_{\mathrm X}=\operatorname{rank}(\mathbf F_{\mathrm X})$, and let $\mathbf Q_{\mathrm X}$ have orthonormal columns spanning $\operatorname{range}(\mathbf F_{\mathrm X})$. By the mixed-product property,
	\[
		\widetilde{\mathbf Q}_j=\mathbf Q_{\mathrm R}\otimes\mathbf Q_\psi\otimes\mathbf Q_{\mathrm L}
	\]
	has orthonormal columns spanning $\operatorname{range}(\widetilde{\boldsymbol\Phi}_j)$, and $\operatorname{rank}(\widetilde{\boldsymbol\Phi}_j)=t_{\mathrm L}t_\psi t_{\mathrm R}>0$. By Definition~\ref{def:leverage} and $\|\mathbf x\otimes\mathbf y\|_2=\|\mathbf x\|_2\|\mathbf y\|_2$, we obtain
	\begin{align*}
		\zeta^{(j)}_{\boldsymbol\alpha}
		=\frac{\|\widetilde{\mathbf Q}_j(\boldsymbol\alpha,:)\|_2^2}{t_{\mathrm L}t_\psi t_{\mathrm R}}
		&=\frac{\|\mathbf Q_{\mathrm L}(\boldsymbol\alpha_{<j},:)\|_2^2}{t_{\mathrm L}}
		\cdot\frac{\|\mathbf Q_\psi(\alpha_j,:)\|_2^2}{t_\psi}
		\cdot\frac{\|\mathbf Q_{\mathrm R}(\boldsymbol\alpha_{>j},:)\|_2^2}{t_{\mathrm R}}\\
		&=\zeta_j^{\mathrm L}(\boldsymbol\alpha_{<j})
		\,\zeta_j^\psi(\alpha_j)
		\,\zeta_j^{\mathrm R}(\boldsymbol\alpha_{>j}),
	\end{align*}
	which proves \eqref{eq:lr-leverage-product}.
\end{proof}

\subsection{Proofs for subsection~\ref{subsec:th-approx}}\label{app:th-approx}

\begin{proof}[Proof of Lemma~\ref{lem:cwr-core}]
	For each $j=1,\ldots,d$, let $\widetilde{\mathbf H}^{(j)}$ be obtained by replacing each entry of $\mathbf H^{(j)}$ with its minimum-norm kernel interpolant in $\mathcal H_j$ at $Z_j$. Since each $\widetilde{\mathbf H}^{(j)}$ has entries in $\operatorname{span}\{\psi_1^{(j)},\ldots,\psi_{M_j}^{(j)}\}$ and $K(\mathbf x,\mathbf z)=\prod_{j=1}^d K_j(x_j,z_j)$, the resulting TT function belongs to $\operatorname{span}\{K(\cdot,\mathbf z):\mathbf z\in Z\}$ and agrees with $u$ on $Z$ by construction. By uniqueness of the interpolant in this span, we have
	\[
		\widetilde u(\mathbf x)=\widetilde{\mathbf H}^{(1)}(x_1)\cdots\widetilde{\mathbf H}^{(d)}(x_d).
	\]
	Since the interpolated cores retain their original dimensions, it follows that $\widetilde u|_\Gamma\in\mathcal M_{\mathbf r,\mathbf M}$.
	
	By the standard RKHS interpolation error estimate~\cite[Chapter~11]{Wendland2005} and $K(\mathbf x,\mathbf x)=1$, we have $|u(\mathbf x)-\widetilde u(\mathbf x)|\le P_Z(\mathbf x)\|u\|_{\mathcal H_K}$, where
	\begin{align*}
		P_Z(\mathbf x)^2
		&=1-\Bigl(\bigotimes_{j=1}^d\boldsymbol\psi_j(x_j)\Bigr)^{\!\top}
		\Bigl(\bigotimes_{j=1}^d\mathbf K_{Z_j}\Bigr)^{-1}
		\Bigl(\bigotimes_{j=1}^d\boldsymbol\psi_j(x_j)\Bigr) \\
		&=1-\prod_{j=1}^d\boldsymbol\psi_j(x_j)^\top\mathbf K_{Z_j}^{-1}\boldsymbol\psi_j(x_j)
		\le\eta_{\mathbf M}^2
	\end{align*}
	for all $\mathbf x\in\Gamma$, where the equality follows from the mixed-product property of the Kronecker product and the inequality holds because each factor lies in $[0,1]$. Taking the root-mean-square norm over $\Gamma$ yields \eqref{eq:cwr-core-bound}.
\end{proof}

To ensure that the minimum in Theorem~\ref{thm:cwr-error} is attained, we next establish an auxiliary result on the closedness of the model class $\mathcal M_{\mathbf r,\mathbf M}$.

\begin{lemma}\label{lem:cwr-attainment}
	Let $\boldsymbol\Psi_j=(K_j(x_{j,\alpha_j},z_{ji}))_{\alpha_j,i}\in\mathbb R^{N_j\times M_j}$ and $\boldsymbol\Psi=\boldsymbol\Psi_d\otimes\cdots\otimes\boldsymbol\Psi_1$. Let $W=\operatorname{range}(\boldsymbol\Psi)$, and let $\mathcal T_{\mathbf r}$ be the set of grid vectors whose associated tensors have $j$th TT unfolding ranks at most $r_j$ for $j=1,\ldots,d-1$. Then
	\begin{equation}\label{eq:cwr-closed}
		\mathcal M_{\mathbf r,\mathbf M}=W\cap\mathcal T_{\mathbf r}.
	\end{equation}
	In particular, $\mathcal M_{\mathbf r,\mathbf M}$ is nonempty and closed, and when $\mathbf A$ is nonsingular, the least-squares problem in Theorem~\ref{thm:cwr-error} admits a global minimizer.
\end{lemma}

\begin{proof}
	\emph{Step 1: Inclusion $\mathcal M_{\mathbf r,\mathbf M}\subseteq W\cap\mathcal T_{\mathbf r}$.}
	Expanding each core in \eqref{eq:lr-function}--\eqref{eq:lr-cores} shows that every vector in $\mathcal M_{\mathbf r,\mathbf M}$ lies in $W$. Moreover, grouping the first $j$ cores and the remaining $d-j$ cores factors the $j$th unfolding through $\mathbb R^{r_j}$, so its rank is at most $r_j$. Hence $\mathcal M_{\mathbf r,\mathbf M}\subseteq W\cap\mathcal T_{\mathbf r}$.

	\emph{Step 2: Reverse inclusion $W\cap\mathcal T_{\mathbf r}\subseteq\mathcal M_{\mathbf r,\mathbf M}$.}
	Let $\mathbf w\in W\cap\mathcal T_{\mathbf r}$ with associated tensor $\mathcal W$, and let $\boldsymbol\Psi_j^\dagger$ denote the Moore--Penrose pseudoinverse of $\boldsymbol\Psi_j$. Define the coefficient tensor $\mathcal D\in\mathbb R^{M_1\times\cdots\times M_d}$ by $\operatorname{vec}(\mathcal D)=(\boldsymbol\Psi_d^\dagger\otimes\cdots\otimes\boldsymbol\Psi_1^\dagger)\mathbf w$. Since $\mathbf w\in W$ and $\boldsymbol\Psi_j\boldsymbol\Psi_j^\dagger\boldsymbol\Psi_j=\boldsymbol\Psi_j$, the mixed-product property gives $\boldsymbol\Psi\operatorname{vec}(\mathcal D)=\mathbf w$. Moreover, the $j$th TT unfolding of $\mathcal D$ is given by
	\[
		\mathbf D_{\langle j\rangle}
		=(\boldsymbol\Psi_j^\dagger\otimes\cdots\otimes\boldsymbol\Psi_1^\dagger)
		\mathbf W_{\langle j\rangle}
		(\boldsymbol\Psi_d^\dagger\otimes\cdots\otimes\boldsymbol\Psi_{j+1}^\dagger)^\top.
	\]
	Hence $\operatorname{rank}(\mathbf D_{\langle j\rangle})\le r_j$, and by~\cite[Theorem~2.1]{Oseledets2011}, $\mathcal D$ admits a TT representation with ranks at most $\mathbf r$. Taking its TT core slices as the coefficient matrices in \eqref{eq:lr-cores}, with zero padding if necessary, yields a kernel-based functional TT representation whose grid restriction is $\boldsymbol\Psi\operatorname{vec}(\mathcal D)=\mathbf w$. Hence $\mathbf w\in\mathcal M_{\mathbf r,\mathbf M}$, proving \eqref{eq:cwr-closed}.

	\emph{Step 3: Closedness and attainment.}
	The subspace $W$ is closed, and each unfolding rank constraint defines a closed set; hence $\mathcal M_{\mathbf r,\mathbf M}$ is closed by \eqref{eq:cwr-closed}, and it is nonempty since $\mathbf 0\in\mathcal M_{\mathbf r,\mathbf M}$. When $\mathbf A$ is nonsingular, the residual $\|\mathbf A\mathbf u-\mathbf b\|_\Gamma$ is continuous and coercive on $\mathbb R^n$, since $\|\mathbf A\mathbf u-\mathbf b\|_\Gamma\ge\|\mathbf A^{-1}\|_2^{-1}\|\mathbf u\|_\Gamma-\|\mathbf b\|_\Gamma$. Restricting the objective to a sufficiently large closed ball reduces the minimization to a nonempty compact set, so a global minimizer exists.
\end{proof}

We now prove the solution-error bound.

\begin{proof}[Proof of Theorem~\ref{thm:cwr-error}]
	By Lemma~\ref{lem:cwr-attainment}, the least-squares problem in Theorem~\ref{thm:cwr-error} admits a global minimizer. Let $\overline{\mathbf u}\in\mathcal M_{\mathbf r,\mathbf M}$ be any such minimizer. By Lemma~\ref{lem:cwr-tt}, $\|\mathbf u^\star-\mathbf w_{\mathbf r}\|_\Gamma\le\delta_{\mathbf r}$. For each $j=1,\ldots,d$, we replace each mode-$2$ fiber of the $j$th TT--SVD core of $\mathcal U_{\mathbf r}$ with its minimum-norm kernel interpolant in $\mathcal H_j$ on $\Gamma_j$. The same uniqueness argument as in the proof of Lemma~\ref{lem:cwr-core} (with $Z$ replaced by $\Gamma$) shows that the minimum-norm kernel interpolant $v_{\mathbf r}$ of $\mathbf w_{\mathbf r}$ on $\Gamma$ is an RKHS TT function of ranks at most $\mathbf r$ satisfying $v_{\mathbf r}|_\Gamma=\mathbf w_{\mathbf r}$.
	Applying Lemma~\ref{lem:cwr-core} to $v_{\mathbf r}$ yields its minimum-norm kernel interpolant $\widetilde v_{\mathbf r}$ at $Z$, which satisfies $\widetilde v_{\mathbf r}|_\Gamma\in\mathcal M_{\mathbf r,\mathbf M}$ and
	\[
		\|\mathbf u^\star-\widetilde v_{\mathbf r}|_\Gamma\|_\Gamma
		\le\|\mathbf u^\star-v_{\mathbf r}|_\Gamma\|_\Gamma+\|(v_{\mathbf r}-\widetilde v_{\mathbf r})|_\Gamma\|_\Gamma
		\le\delta_{\mathbf r}+\eta_{\mathbf M}\|v_{\mathbf r}\|_{\mathcal H_K}.
	\]
	Using $\mathbf A\mathbf u^\star=\mathbf b$ and the optimality of $\overline{\mathbf u}$ over $\mathcal M_{\mathbf r,\mathbf M}$, we obtain
	\[
		\|\overline{\mathbf u}-\mathbf u^\star\|_\Gamma
		\le\|\mathbf A^{-1}\|_2\|\mathbf A\overline{\mathbf u}-\mathbf b\|_\Gamma
		\le\|\mathbf A^{-1}\|_2\|\mathbf A(\widetilde v_{\mathbf r}|_\Gamma-\mathbf u^\star)\|_\Gamma
		\le\kappa_2(\mathbf A)\|\widetilde v_{\mathbf r}|_\Gamma-\mathbf u^\star\|_\Gamma.
	\]
	Combining the preceding two inequalities proves \eqref{eq:cwr-final}.
\end{proof}

\subsection{Proofs for subsection~\ref{subsec:th-step}}\label{app:th-step}

We next establish the deterministic quasi-optimality bounds for a sampled core update and then derive the sample-size bound for the tailored leverage-score sampling strategy.

\begin{proof}[Proof of Theorem~\ref{thm:sk-core}]
	Let $\mathbf e=\mathbf c_j^S-\mathbf c_j^\star$. The first-order optimality conditions of the full and sampled problems \eqref{eq:lr-core-problem} and \eqref{eq:lr-sampled-problem} are
	\[
		\frac1n\mathbf B_j^\top(\mathbf B_j\mathbf c_j^\star-\mathbf b)+\lambda\mathbf c_j^\star=\mathbf 0,
		\qquad
		\frac1n\mathbf B_j^\top\mathbf S^\top\mathbf S(\mathbf B_j\mathbf c_j^S-\mathbf b)+\lambda\mathbf c_j^S=\mathbf 0.
	\]
	Subtracting the first optimality condition from the second, using the definitions of $\mathbf e$ and $\boldsymbol\rho_j^\star$, and multiplying on the left by $\mathbf e^\top$, we obtain the error identity
	\begin{equation}\label{eq:app-sk-normal}
		\frac1n\|\mathbf S\mathbf B_j\mathbf e\|_2^2+\lambda\|\mathbf e\|_2^2
		=\Bigl\langle\frac{\mathbf B_j\mathbf e}{\sqrt n},\ (\mathbf S^\top\mathbf S-\mathbf I)\boldsymbol\rho_j^\star\Bigr\rangle.
	\end{equation}

	Since $\mathbf B_j\mathbf e\in\operatorname{range}(\mathbf Q_j)$ and $\mathbf Q_j$ has orthonormal columns, we have $\mathbf B_j\mathbf e=\mathbf Q_j\mathbf Q_j^\top\mathbf B_j\mathbf e$ and $\|\mathbf Q_j^\top\mathbf B_j\mathbf e\|_2=\|\mathbf B_j\mathbf e\|_2$. To lower-bound the left-hand side of \eqref{eq:app-sk-normal}, 
	we use condition~(i):
	\[
		\|\mathbf S\mathbf B_j\mathbf e\|_2^2
		=(\mathbf Q_j^\top\mathbf B_j\mathbf e)^\top(\mathbf Q_j^\top\mathbf S^\top\mathbf S\mathbf Q_j)(\mathbf Q_j^\top\mathbf B_j\mathbf e)
		\ge\frac12\|\mathbf Q_j^\top\mathbf B_j\mathbf e\|_2^2
		=\frac12\|\mathbf B_j\mathbf e\|_2^2,
	\]
	so, as $\lambda\ge0$, the left-hand side of \eqref{eq:app-sk-normal} is at least $\frac12\|\mathbf e\|_{\mathbf H_j}^2$. To upper-bound the right-hand side of \eqref{eq:app-sk-normal}, we use $\mathbf B_j\mathbf e=\mathbf Q_j\mathbf Q_j^\top\mathbf B_j\mathbf e$, Cauchy--Schwarz, $n^{-1/2}\|\mathbf B_j\mathbf e\|_2\le\|\mathbf e\|_{\mathbf H_j}$, and condition~(ii):
	\begin{align*}
		\Bigl\langle\frac{\mathbf B_j\mathbf e}{\sqrt n},\ (\mathbf S^\top\mathbf S-\mathbf I)\boldsymbol\rho_j^\star\Bigr\rangle
		&=\Bigl\langle\mathbf Q_j^\top\frac{\mathbf B_j\mathbf e}{\sqrt n},\ \mathbf Q_j^\top(\mathbf S^\top\mathbf S-\mathbf I)\boldsymbol\rho_j^\star\Bigr\rangle \\
		&\le\|\mathbf e\|_{\mathbf H_j}\,\bigl\|\mathbf Q_j^\top(\mathbf S^\top\mathbf S-\mathbf I)\boldsymbol\rho_j^\star\bigr\|_2
		\le\frac{\sqrt\varepsilon}{2}\|\mathbf e\|_{\mathbf H_j}\|\boldsymbol\rho_j^\star\|_2.
	\end{align*}
	Combining the two bounds with \eqref{eq:app-sk-normal} (including the case $\|\mathbf e\|_{\mathbf H_j}=0$) and using $\|\boldsymbol\rho_j^\star\|_2^2\le2f_j(\mathbf c_j^\star)$ yields
	\begin{equation}\label{eq:app-sk-energy}
		\|\mathbf e\|_{\mathbf H_j}^2
		\le\varepsilon\|\boldsymbol\rho_j^\star\|_2^2
		\le2\varepsilon f_j(\mathbf c_j^\star),
	\end{equation}
	which proves the error bound in \eqref{eq:sk-local-relative}. Finally, since $f_j$ is quadratic with minimizer $\mathbf c_j^\star$, we have $f_j(\mathbf c_j^S)-f_j(\mathbf c_j^\star)=\frac12\|\mathbf e\|_{\mathbf H_j}^2$, which together with \eqref{eq:app-sk-energy} proves the objective bound in \eqref{eq:sk-local-relative}.
\end{proof}

\begin{proof}[Proof of Corollary~\ref{cor:sk-sample}]
	We first bound the ratio between the leverage scores of $\mathbf B_j$ and the approximate sampling probabilities $\widehat\zeta^{(j)}$, and then show that conditions~(i) and~(ii) of Theorem~\ref{thm:sk-core} each fail with probability at most $\delta/2$.

	\emph{Step 1: Leverage-score ratio bound.}
	Let $q=\operatorname{rank}(\mathbf B_j)\le p_j$ and $t_j=\operatorname{rank}(\widetilde{\boldsymbol\Phi}_j)$, and let $\widetilde{\mathbf Q}_j$ have orthonormal columns spanning $\operatorname{range}(\widetilde{\boldsymbol\Phi}_j)$. Since $\widetilde{\boldsymbol\Phi}_j\in\mathbb R^{n\times(R_{j-1}R_j)^2p_j}$, we have $t_j\le(R_{j-1}R_j)^2p_j=\gamma_j\omega_j$, where $\omega_j=(R_{j-1}R_j)^2p_j/\gamma_j$.
	By Proposition~\ref{prop:enlarged-frame}, $\operatorname{range}(\mathbf B_j)\subseteq\operatorname{range}(\widetilde{\boldsymbol\Phi}_j)$, so the relation $\mathbf Q_j=\widetilde{\mathbf Q}_j(\widetilde{\mathbf Q}_j^\top\mathbf Q_j)$ holds, where $\widetilde{\mathbf Q}_j^\top\mathbf Q_j$ has orthonormal columns. Because $\zeta^{(j)}$ is the normalized leverage-score distribution of $\widetilde{\boldsymbol\Phi}_j$, for every $\boldsymbol\alpha\in\Lambda$ with $i=\iota(\boldsymbol\alpha)$ we have
	\[
		\|\mathbf Q_j(i,:)\|_2^2=\bigl\|\widetilde{\mathbf Q}_j(i,:)\widetilde{\mathbf Q}_j^\top\mathbf Q_j\bigr\|_2^2
		\le\|\widetilde{\mathbf Q}_j(i,:)\|_2^2
		=t_j\zeta_{\boldsymbol\alpha}^{(j)}.
	\]
	By assumption~\eqref{eq:sk-approx-lev}, $\widehat\zeta_{\boldsymbol\alpha}^{(j)}>0$ whenever $\|\mathbf Q_j(i,:)\|_2>0$. Moreover,
	\begin{equation}\label{eq:app-sk-ratio}
		\frac{\|\mathbf Q_j(i,:)\|_2^2}{\widehat\zeta_{\boldsymbol\alpha}^{(j)}}
		\le\frac{t_j}{\gamma_j}
		\le\omega_j
		\qquad\text{whenever }\widehat\zeta_{\boldsymbol\alpha}^{(j)}>0.
	\end{equation}

	Let $\boldsymbol\alpha_1,\ldots,\boldsymbol\alpha_m$ be grid points sampled independently from $\widehat\zeta^{(j)}$ and set $i_a=\iota(\boldsymbol\alpha_a)$. Since the other cores are fixed before sampling, $\mathbf Q_j$ and $\boldsymbol\rho_j^\star$ are independent of $\mathbf S$.

	\emph{Step 2: Verification of condition~(i).}
	By Definition~\ref{def:sampling}, $\mathbf Q_j^\top\mathbf S^\top\mathbf S\mathbf Q_j=\sum_{a=1}^m\mathbf Y_a$, where $\mathbf Y_a=\mathbf Q_j(i_a,:)^\top\mathbf Q_j(i_a,:)/(m\,\widehat\zeta_{\boldsymbol\alpha_a}^{(j)})$.
	The matrices $\mathbf Y_a$ are independent and positive semidefinite. Since $\mathbf Q_j(\iota(\boldsymbol\alpha),:)=\mathbf 0$ whenever $\widehat\zeta_{\boldsymbol\alpha}^{(j)}=0$, we have $\mathbb E[\sum_{a=1}^m\mathbf Y_a]=\mathbf I_q$. Moreover, by \eqref{eq:app-sk-ratio}, $\|\mathbf Y_a\|_2\le\omega_j/m$. Applying the matrix Chernoff inequality~\cite{Tropp2012} and using $q\le p_j$ yields
	\[
		\mathbb P\!\left\{\bigl\|\mathbf Q_j^\top\mathbf S^\top\mathbf S\mathbf Q_j-\mathbf I_q\bigr\|_2>\frac12\right\}
		\le2q\exp\!\left(-\frac{m}{12\omega_j}\right)
		\le2p_j\exp\!\left(-\frac{m}{12\omega_j}\right)
		\le\frac\delta2,
	\]
	where the last inequality follows from the first branch of \eqref{eq:sk-embedding-sample}.

	\emph{Step 3: Verification of condition~(ii).}
	Set $\mathbf z=\mathbf Q_j^\top(\mathbf S^\top\mathbf S-\mathbf I)\boldsymbol\rho_j^\star$ and define the independent random vectors
	\[
		\mathbf w_a=\frac{\rho_{j,i_a}^\star}{\widehat\zeta_{\boldsymbol\alpha_a}^{(j)}}\mathbf Q_j(i_a,:)^\top,
		\qquad a=1,\ldots,m,
	\]
	where $\rho_{j,i}^\star$ denotes the $i$th entry of $\boldsymbol\rho_j^\star$. Again, since $\widehat\zeta_{\boldsymbol\alpha}^{(j)}=0$ forces $\mathbf Q_j(\iota(\boldsymbol\alpha),:)=\mathbf 0$, we have $\mathbb E\mathbf w_a=\mathbf Q_j^\top\boldsymbol\rho_j^\star$ and thus $\mathbf z=\frac1m\sum_{a=1}^m(\mathbf w_a-\mathbb E\mathbf w_a)$ with $\mathbb E\mathbf z=\mathbf 0$. Since the $\mathbf w_a$ are independent and identically distributed, by \eqref{eq:app-sk-ratio} we have
	\begin{equation}\label{eq:app-sk-second-moment}
		\mathbb E\|\mathbf z\|_2^2
		\le\frac1m\,\mathbb E\|\mathbf w_1\|_2^2
		=\frac1m\sum_{\boldsymbol\alpha:\,\widehat\zeta_{\boldsymbol\alpha}^{(j)}>0}
		\frac{\|\mathbf Q_j(\iota(\boldsymbol\alpha),:)\|_2^2}{\widehat\zeta_{\boldsymbol\alpha}^{(j)}}|\rho_{j,\iota(\boldsymbol\alpha)}^\star|^2
		\le\frac{\omega_j}{m}\|\boldsymbol\rho_j^\star\|_2^2.
	\end{equation}
	If $\boldsymbol\rho_j^\star=\mathbf 0$, condition~(ii) holds trivially. Otherwise, Markov's inequality and \eqref{eq:app-sk-second-moment} give
	\[
		\mathbb P\!\left\{\|\mathbf z\|_2^2>\frac\varepsilon4\|\boldsymbol\rho_j^\star\|_2^2\right\}
		\le\frac{4\omega_j}{m\varepsilon}
		\le\frac\delta2,
	\]
	by the second branch of \eqref{eq:sk-embedding-sample}.

	Finally, taking a union bound over Steps~2 and~3 shows that conditions~(i) and~(ii) hold simultaneously with probability at least $1-\delta$, whence Theorem~\ref{thm:sk-core} implies \eqref{eq:sk-local-relative} on the same event.
\end{proof}

\subsection{Proof for subsection~\ref{subsec:sk-convergence}}\label{app:sk-convergence}
Finally, we prove the convergence of the sketched alternating least-squares algorithm by verifying sufficient decrease, boundedness, a gradient bound, and the Kurdyka--\L{}ojasiewicz (K-\L{}) property.

\begin{proof}[Proof of Theorem~\ref{thm:sk-convergence}]
	For each sweep $t\ge0$ and $j=0,1,\ldots,d$, let $\boldsymbol\theta^{[t,j]}=\bigl(\mathbf c_1^{[t+1]},\ldots,\mathbf c_j^{[t+1]},\mathbf c_{j+1}^{[t]},\ldots,\mathbf c_d^{[t]}\bigr)$, so that $\boldsymbol\theta^{[t,0]}=\boldsymbol\theta^{[t]}$ and $\boldsymbol\theta^{[t,d]}=\boldsymbol\theta^{[t+1]}$. To apply~\cite[Theorem~2.9]{AttouchBolteSvaiter2013}, 
	we verify the following four conditions:
	\begin{enumerate}
		\item[(i)] the sequence $\{\boldsymbol\theta^{[t]}\}$ satisfies the sufficient decrease property \eqref{eq:sk-sufficient-decrease};
		\item[(ii)] the sequence $\{\boldsymbol\theta^{[t]}\}$ is bounded and satisfies the continuity condition;
		\item[(iii)] the sequence $\{\boldsymbol\theta^{[t]}\}$ satisfies a gradient bound;
		\item[(iv)] the objective $J_S$ has the K-\L{} property.
	\end{enumerate}

	\emph{Condition~(i).}
	With the remaining cores fixed at $\boldsymbol\theta^{[t,j-1]}$, $J_S$ is a strictly convex quadratic function of $\mathbf c_j$ whose Hessian $\mathbf H_{S,j}=n^{-1}\mathbf B_j^\top\mathbf S^\top\mathbf S\mathbf B_j+\lambda\mathbf I_{p_j}$ (with $\mathbf B_j$ evaluated at $\boldsymbol\theta^{[t,j-1]}$) satisfies $\mathbf v^\top\mathbf H_{S,j}\mathbf v\ge\lambda\|\mathbf v\|_2^2$ for all $\mathbf v\in\mathbb R^{p_j}$. Because $\mathbf c_j^{[t+1]}$ minimizes this quadratic subproblem exactly, the gradient of $J_S$ with respect to $\mathbf c_j$ vanishes at $\boldsymbol\theta^{[t,j]}$, and exact Taylor expansion gives
	\[
		J_S(\boldsymbol\theta^{[t,j-1]})-J_S(\boldsymbol\theta^{[t,j]})
		=\frac12\|\mathbf c_j^{[t+1]}-\mathbf c_j^{[t]}\|_{\mathbf H_{S,j}}^2
		\ge\frac\lambda2\|\mathbf c_j^{[t+1]}-\mathbf c_j^{[t]}\|_2^2.
	\]
	Summing over $j=1,\ldots,d$ yields \eqref{eq:sk-sufficient-decrease}.

	\emph{Condition~(ii).}
	By the blockwise decrease in the verification of condition~(i), $J_S(\boldsymbol\theta^{[t,j]})\le J_S(\boldsymbol\theta^{[0]})$ for all $t\ge0$ and $j=0,\ldots,d$. Since $\lambda>0$ and $J_S(\boldsymbol\theta)\ge\frac\lambda2\|\boldsymbol\theta\|_2^2$, all iterates and intermediate states $\boldsymbol\theta^{[t,j]}$ lie in the compact level set $\mathcal L_0=\{\boldsymbol\theta:J_S(\boldsymbol\theta)\le J_S(\boldsymbol\theta^{[0]})\}$. Hence $\{\boldsymbol\theta^{[t]}\}$ is bounded and admits a convergent subsequence, along which $J_S$ converges to its value at the limit, since $J_S$ is a polynomial and hence continuous.

	\emph{Condition~(iii).}
	Since $\mathcal L_0$ is compact, it is contained in a compact convex ball $\mathcal B$. Because $J_S$ is a polynomial in $\boldsymbol\theta$, its gradient $\nabla J_S$ is $L$-Lipschitz continuous on $\mathcal B$ for some constant $L>0$. Using the block optimality condition $\nabla_{\mathbf c_j}J_S(\boldsymbol\theta^{[t,j]})=\mathbf 0$, we obtain for each $j=1,\ldots,d$,
	\begin{align*}
		\|\nabla_{\mathbf c_j}J_S(\boldsymbol\theta^{[t+1]})\|_2
		&=\|\nabla_{\mathbf c_j}J_S(\boldsymbol\theta^{[t+1]})-\nabla_{\mathbf c_j}J_S(\boldsymbol\theta^{[t,j]})\|_2 \\
		&\le L\|\boldsymbol\theta^{[t+1]}-\boldsymbol\theta^{[t,j]}\|_2
		\le L\|\boldsymbol\theta^{[t+1]}-\boldsymbol\theta^{[t]}\|_2.
	\end{align*}
	Combining all $d$ blocks gives $\|\nabla J_S(\boldsymbol\theta^{[t+1]})\|_2\le\sqrt d\,L\,\|\boldsymbol\theta^{[t+1]}-\boldsymbol\theta^{[t]}\|_2$ for all $t\ge0$.

	\emph{Condition~(iv).}
	Since $J_S(\boldsymbol\theta)$ is a polynomial in $\boldsymbol\theta$, it is a semi-algebraic function and therefore satisfies the K-\L{} property at every point~\cite{AttouchBolteSvaiter2013}.

	By conditions~(i)--(iv) and~\cite[Theorem~2.9]{AttouchBolteSvaiter2013}, the sequence $\{\boldsymbol\theta^{[t]}\}$ has finite length, $\sum_{t=0}^\infty\|\boldsymbol\theta^{[t+1]}-\boldsymbol\theta^{[t]}\|_2<\infty$, and converges to a stationary point $\overline{\boldsymbol\theta}$ of $J_S$.
\end{proof}

\raggedbottom
\bibliographystyle{siamplain}
\bibliography{bib/references}

\end{document}